\documentclass[11pt]{article}
\pdfoutput=1
\usepackage{fullpage}
\usepackage{booktabs}
\usepackage{multirow}
\usepackage[utf8]{inputenc}
\usepackage{amsthm,amssymb}
\usepackage{amsmath}
\usepackage{tcolorbox}
\usepackage{thmtools}
\usepackage{mathtools}
\usepackage{subcaption,thm-restate}
\usepackage[mathcal,mathscr]{eucal}
\usepackage{epsfig,graphicx,graphics,color}
\usepackage{caption}
\usepackage{enumerate}
\usepackage{enumitem}
\usepackage[sort]{natbib}
 \bibpunct[, ]{(}{)}{,}{a}{}{,}\def\newblock{\ }
\usepackage{titling}
\usepackage{hyperref}
\usepackage{verbatim}

\usepackage[margin=1in]{geometry}

\hypersetup{
    colorlinks=true,
    linkcolor=blue,
    citecolor=red,
    filecolor=magenta,
    urlcolor=cyan,
    linktocpage=true
}
\usepackage{thm-restate}
\usepackage{cleveref}
\usepackage{float}
\usepackage{algpseudocode}
\usepackage{rotating}
\usepackage{makecell}
\usepackage{pdfpages}
\usepackage{graphicx}
\usepackage{subcaption}
\usepackage{algorithm}

\usepackage{longtable}
\usepackage{booktabs,siunitx,array,threeparttable}
\usepackage{pdflscape}
\usepackage[nolist]{acronym}
\usepackage{tikz}
\usepackage{pgfplots}
\pgfplotsset{compat=1.18}
\usepackage{setspace}
\algnewcommand{\Input}[1]{\State \textbf{Input:} #1}
\algnewcommand{\Output}[1]{\State \textbf{Output:} #1}

\acrodef{DARP}[DARP]{Dial-a-Ride Problem}
\acrodef{DARPSC}[DARP-SC]{Dial-a-Ride Problem with Service Commitments}
\acrodef{PDP}[PDP]{Pickup and Delivery Problem}
\acrodef{TSP}[TSP]{Travelling Salesman Problem}
\acrodef{OP}[OP]{Orienteering Problem}
\acrodef{MILP}[MILP]{Mixed-Integer Linear Program}

\theoremstyle{plain}
\newtheorem{theorem}{Theorem}
\newtheorem{lemma}[theorem]{Lemma}

\theoremstyle{definition}

\renewenvironment{proof}[1]{\par\noindent{\itshape #1}\space\ignorespaces}{\par\medskip}
\newcommand{\Halmos}{\ensuremath{\quad\square}}

\DeclarePairedDelimiter\floor{\lfloor}{\rfloor}

\def\final{0}  \ifnum\final=0
\newcommand{\mnote}[1]{{\color{orange}[{\tiny \textbf{Malte:} \bf #1}]\marginpar{\color{orange}*}}}
\newcommand{\jnote}[1]{{\color{red}[{\tiny \textbf{Julian:} \bf #1}]\marginpar{\color{red}*}}}
\newcommand{\lnote}[1]{{\color{blue}[{\tiny \textbf{Lina:} \bf #1}]\marginpar{\color{blue}*}}}
\newcommand{\anote}[1]{{\color{purple}[{\tiny \textbf{Arne:} \bf #1}]\marginpar{\color{purple}*}}}
\else
\newcommand{\mnote}[1]{}
\newcommand{\jnote}[1]{}
\newcommand{\lnote}[1]{}
\newcommand{\anote}[1]{}
\fi
\usepackage{authblk}

\title{Service Commitments in Dial-a-Ride Problems with Stochastic Demand}

\date{}

\author{Julian Golak\thanks{Corresponding author.}\hspace{0.4em}}
\author{Arne Schulz}

\affil{\footnotesize Institute of Operations Management, University of Hamburg Business School, Hamburg, Germany.\\ \texttt{\{julian.golak, arne.schulz\}@uni-hamburg.de}}

\begin{document}
\maketitle
\begin{abstract}
In ridepooling, customers with different origins and destinations share a vehicle, so the arrival time of a customer depends on which other customers book.
Providers nevertheless announce an arrival time to each customer, the service commitment, before the customer decides whether to book.
A tight commitment attracts demand but leaves little room for pooling, whereas a generous one eases the routing at the price of lost demand.
We formalise this trade-off for a fleet of capacitated vehicles as the Dial-a-Ride Problem with Service Commitments (DARP-SC).
Every customer accepts the announced commitment with a probability that decreases in the committed time, and the provider then serves a revenue-maximising subset of the accepting customers within their commitments.
We prove that already evaluating the expected revenue of a commitment vector is $\textsf{\#P}$-hard.
We develop an exact mixed-integer formulation, an a-priori formulation, and a sample average approximation.
On Manhattan taxi instances with up to 50 requests, five vehicles and a linear acceptance probability, the exact formulation proves optimality for up to five requests within five hours, the sample average approximation stays on average within 0.5\,\% of the best known revenue for up to 20 requests, which is within 1.2\,\% of the optimum with 95\,\% confidence, and the a-priori formulation solves every instance in seconds at a loss of 1--6\,\%.
There, revenue-maximising commitments serve only 52--77\,\% of the accepting customers, serving all of them costs up to 6\,\% of revenue, and the best uniform detour allowance forgoes 10--15\,\% of the revenue of optimised commitments.
\end{abstract}

\noindent
\textbf{Keywords:} ridepooling, dial-a-ride problem, service commitments, two-stage stochastic programming, decision-dependent uncertainty, sample average approximation

\section{Introduction} \label{sec:Introduction}
Ridepooling serves the trips of several customers with one shared vehicle, which reduces the distance travelled and the emissions caused.
In large cities, however, customers can choose among several modes of transport, often including their own car, and they only book a pooled ride that is attractive to them.
A pooled ride is attractive if the customer reaches the destination with little or no detour compared with a direct ride.
This requirement works against pooling in two ways.
First, the smaller the detours, the fewer rides can be combined, as only rides whose pickup and delivery locations lie close together in space and time can then share a vehicle.
Second, a customer who is offered a detour that is too long does not book at all, so the provider must weigh the customers' interests when planning its routes.

The underlying routing problem is the Dial-a-Ride Problem (DARP).
Its classical objective is to minimise the total routing cost of the vehicles~\citep[e.g.][]{cordeau2007dial,gschwind2015effective}.
Customer-oriented objectives in the literature minimise the total ride time of the customers alongside the routing cost~\citep{molenbruch2017multi}, the total excess of the arrival times over the earliest possible arrival times~\citep{gaul2022event}, or the sum of the customers' relative detours, with~\citep{pfeiffer2022alns} or without~\citep{pfeiffer2022lower} the maximum relative detour as an additional term.
Our objective is customer-oriented indirectly.
The provider maximises the total expected revenue, and the expected revenue of a customer depends on the probability that the customer accepts the offer, which decreases with increasing detour.
If all revenues are equal, the objective reduces to maximising the expected number of served customers, a common objective of dynamic DARPs~\citep[e.g.][]{schulz2026efficient}.

To the best of our knowledge, no previous work on the DARP optimises the arrival times committed to all customers jointly before the customers decide whether to book.
Usually, customers are assumed to accept every feasible offer, and their interests are represented by time windows at the pickup and delivery locations and by maximum ride time constraints.
Implicitly, such a constraint marks a latest acceptable arrival time, e.g.~the end of the delivery time window.
The customer accepts every offer that arrives by this time and declines every later one.
In practice, however, the provider does not know this time, the customers themselves may not know it either, and it differs between customers.
It is therefore more realistic to assume that a customer accepts an offer with a probability that decreases with the offered arrival time.
Such an acceptance probability function may represent an average customer if the provider cannot distinguish between customers, or it may be customer-specific.
In our setting, the provider announces the arrival time to each customer as a binding service commitment before the customer decides whether to book.
The problem is static, as all requests are known when the commitments are announced~\citep[see][]{cordeau2007dial}, which is the situation of pre-booked services such as paratransit, rural on-demand buses and shuttles, where customers submit their requests with a lead time.
In a dynamic system, it is the building block of a rolling-horizon procedure~\citep[cf.][]{gaul2021solving} that answers the requests of a batching interval together.

Our contributions are as follows:
\begin{enumerate}
    \item We introduce the Dial-a-Ride Problem with Service Commitments (DARP-SC), in which the provider announces binding service commitments before the customers decide whether to book, and formalise it as a two-stage stochastic optimisation problem.
    \item We show that already the evaluation of a given commitment vector is $\textsf{\#P}$-hard.
    \item We derive an exact event-based mixed-integer formulation with one routing subproblem for each non-empty demand realisation.
    \item We develop two heuristics for larger instances, an a-priori formulation and a sample average approximation.
    \item In a computational study on Manhattan taxi instances with up to 50 requests and five vehicles, we compare the three methods and derive managerial insights.
    Within five hours of computing time, the exact formulation proves optimality on all instances with four and five requests and on 53\,\% of those with six.
    Against the best expected revenue known for each instance, the sample average approximation stays within 0.5\,\% on average for up to 20 requests, whereas the a-priori formulation, which solves every instance and those with 50 requests in 21 seconds on average, falls 1--6\,\% short.
    For up to 20 requests, these best known revenues are on average within 1.2\,\% of the optimum with 95\,\% confidence. Revenue-maximising commitments serve only 52--77\,\% of the accepting customers, yet serving every accepting customer costs up to 6\,\% of revenue, which puts a price on customer attractiveness.
    A uniform detour allowance for all customers, a simple strategy that practitioners can implement without any optimisation, forgoes 10--15\,\% of the optimised revenue.
\end{enumerate}

The paper is organised as follows.
Section~\ref{sec:Literature} reviews the related literature.
Section~\ref{sec:problemDefDARP} describes the problem formally, and Section~\ref{sec:complexity} proves the complexity result.
Section~\ref{sec:scenarioModel} presents the exact formulation and Section~\ref{sec:heuristics} the two heuristics.
Section~\ref{sec:computationFull} reports the computational study, and Section~\ref{sec:conclusion} concludes. 
\section{Literature review} \label{sec:Literature}
The DARP-SC is a static DARP in which the provider's commitments determine the demand it serves.
We therefore review exact formulations of the DARP, customer acceptance and demand management, selective and stochastic DARPs, and two-stage stochastic programming with decision-dependent probabilities.
For heuristics and dynamic DARPs beyond the works cited here, we refer to the surveys by \citet{molenbruch2017typology} and \citet{ho2018survey}.

Dial-a-ride systems were already studied by \citet{wilson1971scheduling}, and early exact work on the DARP is due to \citet{psaraftis1980dynamic}.
For a long time, its most common application has been the transport of elderly people, patients and people with disabilities~\citep{parragh2011introducing,qu2015branch,molenbruch2017multi}.
\citet{cordeau2006branch} proposed a three-index formulation for the DARP and \citet{ropke2007models} two-index formulations. Branch-and-cut-and-price algorithms exist for the PDP with time windows~\citep{ropke2009branch} and the DARP~\citep{gschwind2015effective}, and \citet{rist2021new} presented a fragment-based formulation.
\citet{gaul2022event,gaul2025tight} enforce both capacity and precedence constraints by modelling the state of a vehicle leaving a location as an event that consists of the location and the set of customers on board, so that only feasible events are constructed. The event-based formulation has also been applied in a dynamic rolling-horizon setting~\citep{gaul2021solving}, and our formulations build on it.

DARP formulations usually assume that a customer accepts every offer that respects the time windows and the maximum ride time.
Within the DARP literature, exceptions are \citet{schulz2026efficient}, who consider a dynamic DARP in which the acceptance probability decays exponentially in the customer's weighted relative detour, \citet{haferkamp2024design}, who offers each customer several pickup times and balances the probability that the customer chooses one of them against the routing effort, and the choice-driven dynamic DARP of \citet{sharifazadeh2022choice}, and \citet{bujak2026balancing} with personalised fares.
In the DARP-SC, the setting is static, the acceptance probability decreases linearly in the committed arrival time, all commitments are announced before the customers decide and are optimised jointly against the full distribution of acceptance outcomes, so that the commitment is a demand-management decision that determines which customers book and thereby the demand the routes must serve~\citep[see][]{fleckenstein2023recent,anzenhofer2025potential,haferkamp2022effectiveness}.

The DARP-SC builds on the Travelling Salesman Problem with Service Commitments (TSP-SC) of \citet{schmidt2026optimal}, in which all customers share one uncapacitated vehicle to a common destination, and the provider announces a single commitment to all of them and serves a revenue-maximising subset of the accepting customers in the second stage.
They show that the optimal commitment lies in the finite set of tour lengths of the customer subsets, prove that evaluating a commitment is $\textsf{\#P}$-hard for general travel times and customer-specific data, and solve the problem by subset enumeration and a sampling heuristic.
The two-stage structure, the decreasing acceptance probability and the right to reject carry over to the DARP-SC, whereas with $n$ individual commitments, distinct pickup and delivery locations and a capacitated fleet the candidate set loses its use and the second stage becomes a selective DARP.
Announcing binding arrival times before the demand is known also relates the DARP-SC to the time window assignment vehicle routing problem~\citep{spliet2015time} and to self-imposed time windows~\citep{jabali2015self}, where the demand does not depend on the assigned windows, as well as to time slot management in attended home delivery, where the offered windows, their lengths and their prices steer the customers' choice~\citep{agatz2011time,yang2016choice,mackert2019choice,kohler2020flexible,klein2019differentiated,wassmuth2023demand}.

In the DARP-SC, the provider additionally decides which of the booking customers it serves.
Leaving requests unserved is the defining feature of the selective DARP~\citep{riedler2018solving,rist2022column}, which maximises the number of served requests, and of profit-oriented variants such as the shared-taxi problem of \citet{hosni2014shared} and the DARP with profits of \citet{parragh2015dial}.

All of these works take the set of requests as given, whereas in the DARP-SC the set of booking customers is random.
Uncertainty has entered the DARP literature through cancellations~\citep{xiang2008study,paquay2020recovery}, delays~\citep{paquay2020recovery}, travel times~\citep{schilde2014integrating} and dynamically arriving requests~\citep{ritzinger2022comparison}, mostly with heuristic solution methods.
\citet{lu2022sample} solve a two-stage recourse formulation by a sample average approximation combined with an adaptive large neighbourhood search.
Customers who are present only with a given probability were first studied in the probabilistic travelling salesman problem~\citep{jaillet1985probabilistic,jaillet1988priori}, and \citet{gendreau1995exact} solve the vehicle routing problem with stochastic demands and customers exactly by an integer L-shaped method.
Closest to our setting are two DARPs in which the presence of the customers is uncertain.
\citet{heilporn2011integer} plan an a-priori tour for a single vehicle that skips every customer who is absent at the pickup, and theirs is, to our knowledge, the only stochastic DARP solved exactly.
\citet{ho2011local} consider customers who are present with given probabilities and evaluate a-priori routes in expectation.
Both follow the a-priori optimisation paradigm~\citep{bertsimas1990priori}, which our a-priori formulation applies to the DARP-SC and which has been extended to deadlines~\citep{campbell2008probabilistic} and to a selection of customers~\citep{angelelli2017probabilistic}.
In all of these works, the probabilities are exogenous, whereas in the DARP-SC the probability that a customer is present is set by the provider's own commitment.

Methodologically, the DARP-SC is a two-stage stochastic programme with recourse, which is usually solved as a deterministic equivalent over scenarios with fixed probabilities or by a sample average approximation~\citep{birge2011introduction,kleywegt2002sample}.
Both assume exogenous uncertainty, whereas in the DARP-SC the realisation probabilities depend on the commitments.
The distinction between exogenous and endogenous uncertainty goes back to \citet{jonsbraten1998class}.
Here the decisions alter the distribution itself~\citep{dupacova2006optimization,hellemo2018decision} and not the time at which information is revealed~\citep{goel2006class}, as the acceptance probabilities $p_i(x_i)$ are first-stage variables and their products with the recourse variables make the model bilinear.
Exact linear reformulations exist for special structures, such as the distribution shaping of \citet{laumanns2014distribution}, which builds the realisation probabilities through conditional distributions with linear constraints, and the L-shaped method of \citet{pantuso2025lshaped} for finitely many candidate distributions.
Our exact formulation follows the first idea by building up the probability of each realisation customer by customer along a binary realisation tree, whereas our sample average approximation removes the dependence by a change of variables~\citep{dupacova2006optimization,hellemo2018decision}, generating each customer's decision from an exogenous uniform random variable so that the commitments act only through the recourse function.
 
\section{Problem description}
\label{sec:problemDefDARP}
Let $\mathbb{Z}_+$ denote the positive and $\mathbb{Z}_+^0$ the non-negative integers.
We consider a \emph{provider} operating $K \in \mathbb{Z}_+$ identical \emph{vehicles}, each with \emph{capacity} $Q \in \mathbb{Z}_+$, in a ridepooling setting.
We are given a set of \emph{customer requests} $R = \{1, \ldots, n\}$.
Each request $i \in R$ asks for transportation from its \emph{pickup location} $i^+$ to its \emph{delivery location} $i^-$ for $q_i \in \mathbb{Z}_+$ persons, where $q_i \leq Q$.
The set of pickup locations is $P = \{1^+, \ldots, n^+\}$ and the set of delivery locations is $D = \{1^-, \ldots, n^-\}$.
The vehicle \emph{depot} is location $0$.
The planning horizon starts at time $0$ and is unbounded.
All vehicles are at the depot at time $0$ and may leave it at any later time, and there is no deadline for their return.
We set $q_{i^+} = q_{i^-} = q_i$ and $q_0 = 0$.
Times are measured in integer units, e.g.~minutes.
Let $J = P \cup D \cup \{0\}$ be the set of locations and let $t_{ij} \in \mathbb{Z}_+$ be the \emph{travel time} from location $i$ to location $j \neq i$, where the travel times satisfy the triangle inequality.
For brevity, we write $\tau_i = t_{i^+,i^-}$ for the \emph{direct ride time} of request $i \in R$.
The \emph{service time} at a location is included in its outgoing travel times.

\emph{Customer}~$i \in R$ is available for pickup at location $i^+$ from its \emph{request time} $r_i \in \mathbb{Z}_+^0$ onwards.
We assume that $r_i \geq t_{0,i^+}$.
For a location $j \in P \cup D$, we write $e_j$ and $\ell_j$ for the \emph{earliest} and the \emph{latest} time at which $j$ may be served.
Service at $i^+$ cannot start before the request time, so $e_{i^+} = r_i$.
The earliest possible arrival time at $i^-$ is $e_{i^-} = e_{i^+} + \tau_i$, attained if service at $i^+$ starts at time $r_i$ and the customer is driven directly to $i^-$.
By the triangle inequality, no tour arrives earlier.
We assume that the customer wants to reach delivery location $i^-$ as early as possible, i.e.~the trip becomes less attractive the later the customer arrives.
Furthermore, we assume that the customer is indifferent between spending the additional time waiting at the pickup location and sitting in the vehicle during a detour.
Hence, the commitment concerns the arrival time at $i^-$ only, and we impose neither a separate pickup commitment nor a ride time limit.

Before customers decide whether to use the service, the provider announces to each customer~$i$ an individual \emph{service commitment} $x_i$, an upper bound on the arrival time at the customer's delivery location.
The customer observes only the commitment and \emph{accepts} the offer with a probability that depends on $x_i$ alone, and \emph{declines} it otherwise.
In addition to the pickup and delivery locations and the request time $r_i$, the provider knows this probability as the customer's \emph{acceptance probability function} $p_i: [e_{i^-}, \infty) \rightarrow [0,1]$, which is, with a customer-specific parameter $s_i > 0$,
\begin{equation} \label{eq:paf}
p_i(x_i) = \max\bigl\{0,\; 1 - s_i \cdot (x_i - e_{i^-})\bigr\}.
\end{equation}
From the earliest possible arrival time $e_{i^-}$ on, the acceptance probability decreases linearly from~$1$ at the rate $s_i$ per time unit until it reaches~$0$ at the latest time $\ell_{i^-} = e_{i^-} + 1/s_i$, and remains~$0$ thereafter.
In particular, a customer accepts a direct ride with certainty.
A customer thus becomes less likely to accept an offer as the \emph{detour} $x_i - e_{i^-}$, the excess of the committed over the earliest possible arrival time, grows.
This reflects the customer's alternative mobility options, whose relative attractiveness increases with the detour.
The parameter $s_i$ measures the customer's sensitivity to detours and thereby the price, in lost expected revenue, that the provider pays for imposing a detour on this customer.
Equivalently, customer~$i$ has a latest acceptable arrival time $\theta_i$, its \emph{patience}, uniformly distributed on $[e_{i^-}, \ell_{i^-}]$, and accepts the commitment $x_i$ if and only if $x_i \leq \theta_i$, as $\mathbb{P}(\theta_i \geq x_i) = p_i(x_i)$.

A commitment $x_i \geq \ell_{i^-}$ is never accepted.
Announcing it is equivalent to not offering the service to customer~$i$, so we do not model the exclusion of a customer as a separate decision.
A commitment $x_i < e_{i^-}$ cannot be met by any tour.
Hence, we restrict commitments to $x_i \in [e_{i^-}, \ell_{i^-}]$ without loss of optimality.
We call $x = (x_i)_{i \in R}$ the \emph{commitment vector} and write $\mathcal{X} = \prod_{i \in R} [e_{i^-}, \ell_{i^-}]$ for the set of all commitment vectors.

Each location of a request has a \emph{time window} in which its service must start.
The earliest times $e_{i^+}$ and $e_{i^-}$ follow from the request time, and the latest times follow from the acceptance probability function.
As no customer accepts an arrival after $\ell_{i^-}$, service at the pickup location must start by $\ell_{i^+} = \ell_{i^-} - \tau_i$ for a direct ride to arrive in time.
The time windows are thus $[e_{i^+},\ell_{i^+}]$ at the pickup and $[e_{i^-},\ell_{i^-}]$ at the delivery location, and we also call the latter the \emph{acceptance window} of the customer.
Commitments are binding, so a commitment $x_i$ tightens the delivery time window of customer~$i$ to $[e_{i^-}, x_i]$ and the pickup time window to $[e_{i^+}, x_i - \tau_i]$.

\begin{figure}[htbp]
\begin{center}
\resizebox{\textwidth}{!}{\begin{tikzpicture}[
  pbox/.style={draw, rounded corners, align=center, inner sep=6pt,
               text width=3.5cm, minimum height=1.25cm, fill=white},
  num/.style={draw, circle, fill=white, inner sep=1pt, minimum size=0.52cm},
  blabel/.style={font=\itshape, anchor=west},
  tag/.style={font=\itshape, align=center}
]
\fill[gray!10, rounded corners] (-3.9,1.05) rectangle (18.4,2.95);
\fill[gray!28, rounded corners] (-3.9,-0.95) rectangle (18.4,0.95);
\node[blabel] at (-3.65,2.0) {Customers};
\node[blabel] at (-3.65,0.0) {Provider};

\node[pbox] (A) at (1.8,2.0)  {Customers submit their requests};
\node[pbox] (B) at (6.6,0.0)  {Provider offers individual service commitments};
\node[pbox] (C) at (11.4,2.0) {Customers decide on their booking};
\node[pbox] (D) at (16.2,0.0) {Provider confirms bookings and routes the vehicles};
\node[num] at (A.west) {1};
\node[num] at (B.west) {2};
\node[num] at (C.west) {3};
\node[num] at (D.west) {4};

\draw[->, thick, gray!70] (A) -- (B);
\draw[->, thick, gray!70] (B) -- (C);
\draw[->, thick, gray!70] (C) -- (D);

\node[tag, anchor=north] at (6.6,-1.3) {first stage:\\ commitments chosen\\ under uncertainty};
\node[tag, anchor=north] at (16.2,-1.3) {second stage:\\ routing with\\ known bookings};
\end{tikzpicture}}
\end{center}
\caption{Overview of the booking process. The provider commits before the customers decide, and routes the vehicles once the customers' decisions are known.}
\label{fig:process}
\end{figure}
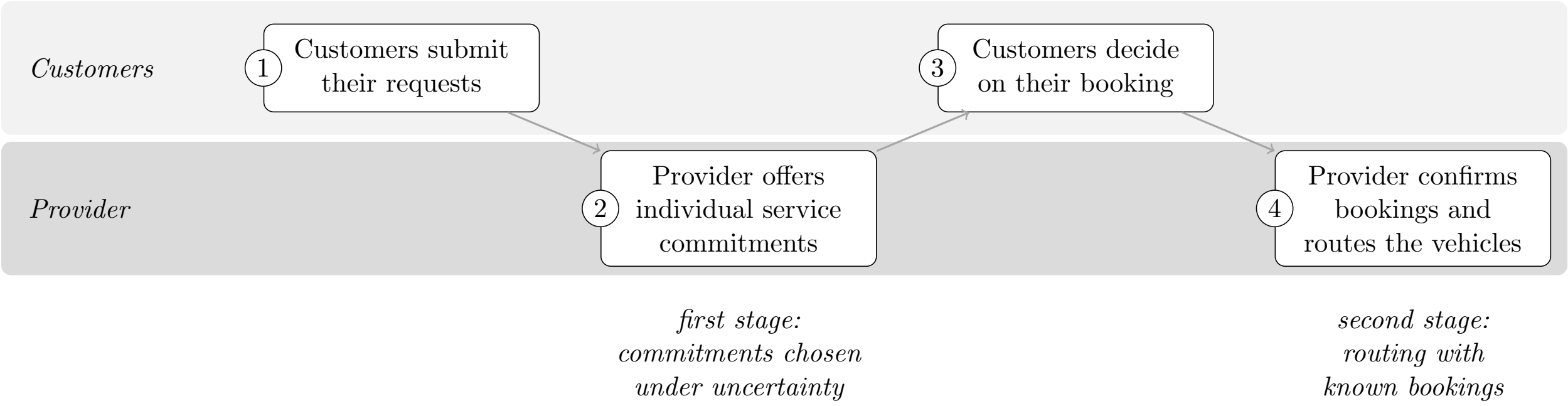

Once the customers have accepted or declined their offers, the provider is still free to \emph{confirm}, i.e.~to \emph{serve}, or to \emph{reject} each accepting customer.
It must reject an accepting customer whose commitment it cannot meet.
Such a confirmation step is a natural safeguard, since the demand is known only once the customers have decided, and it is common practice in on-demand transport, where a request is finally confirmed only once it has been matched with a vehicle.
The decision process of the provider therefore has two stages.
In the \emph{first stage}, the provider decides on the service commitments under uncertainty.
It knows the acceptance probability functions but not the customers' decisions.
The uncertainty is resolved between the two stages, so in the \emph{second stage} the provider knows which customers have accepted the offer.
For each request $i \in R$ whose customers accept the offer and are served, the provider receives the \emph{revenue} $a_i \geq 0$.
The revenue is fixed in advance and does not depend on the commitment. The objective contains no operating cost, as the fleet is given.
The booking process is summarised in Figure~\ref{fig:process}.

We make the following assumptions.
All requests are known at time $0$, and the travel times are deterministic.
Customers decide independently and observe neither each other's decisions nor the system state.
We treat the acceptance probability functions as given, e.g.~estimated from historical offer-acceptance data.
The provider may reject any number of accepting customers at no cost. The transaction is only finalised once both the customer and the provider have confirmed it. Only then is the revenue recognised.

A \emph{tour} is a sequence of locations that starts and ends at the depot, together with the set of requests it serves.
It visits the pickup and the delivery location of each of these requests exactly once and no further location, and it is driven by one vehicle, so at most $K$ tours are driven.
A \emph{schedule} of a tour assigns a service start time to every visited location such that the vehicle leaves the depot at a non-negative time, travels between consecutive locations in the given travel times and may wait at any location.
Given a commitment vector, a tour is \emph{feasible} if it never carries more than $Q$ persons, visits $i^+$ before $i^-$ for every request $i$ it serves, and has a schedule that does not start service at $i^+$ before $r_i$ and starts service at $i^-$ by the commitment $x_i$.

Given a commitment vector $x \in \mathcal{X}$, the set $F \subseteq R$ of accepting customers is random.
We call it a \emph{realisation}.
By independence, the probability that exactly the customers in $F$ accept the offer is
\[
  \mathbb{P}(F \mid x) \;=\; \prod_{i \in F} p_i(x_i) \prod_{i \in R \setminus F} \bigl(1 - p_i(x_i)\bigr).
\]

We formulate the problem as a two-stage stochastic optimisation problem with \emph{decision-dependent uncertainty}.
In the first stage, the provider selects a commitment vector $x$.
In the second stage, after the set of accepting customers $F$ is realised, the provider selects a subset $S \subseteq F$ and at most $K$ feasible tours whose sets of served requests partition $S$.
The overall objective is to find the commitment vector that maximises the expected revenue:
\begin{equation}\label{eq:darp1stage}
  \sup_{x \in \mathcal{X}} \; \mathbb{E}_{F \mid x}\bigl[\mathrm{rev}(x, F)\bigr],
\end{equation}
where, for a given realisation $F$ and commitment vector $x$, the \emph{second-stage revenue} is defined as
\begin{equation}\label{eq:darp2stage}
\begin{aligned}
  \mathrm{rev}(x, F) = \max\Bigl\{ \textstyle\sum_{i \in S} a_i: \;& S \subseteq F, \text{ there exist at most } K \text{ feasible tours} \\
  & \text{whose sets of served requests partition } S \Bigr\}.
\end{aligned}
\end{equation}
That is, the provider serves a revenue-maximising subset of the accepting customers without violating their commitments.
The \emph{expected revenue} is $\mathbb{E}_{F \mid x}[\mathrm{rev}(x,F)] = \sum_{F \subseteq R} \mathbb{P}(F \mid x) \, \mathrm{rev}(x,F)$.
The maximum in Eq.~\eqref{eq:darp2stage} is well defined, as $S = \emptyset$ is feasible for every $F$ (no vehicle leaves the depot) and $F$ has finitely many subsets.
In particular, $\mathrm{rev}(x, \emptyset) = 0$.
The supremum in Eq.~\eqref{eq:darp1stage} is finite, as $\mathrm{rev}(x,F) \leq \sum_{i \in R} a_i$ for all $x$ and $F$.
We refer to the two-stage problem \eqref{eq:darp1stage}--\eqref{eq:darp2stage} as the \ac{DARPSC}.
A \emph{solution} of the \ac{DARPSC} is a commitment vector $x \in \mathcal{X}$, and we call it \emph{optimal} if it attains the supremum in Eq.~\eqref{eq:darp1stage}.
 
\section{Computational complexity} \label{sec:complexity}
Already the second stage of the \ac{DARPSC} is \textsf{NP}-hard, as it contains the feasibility of the \ac{DARP}, i.e. deciding whether all accepting customers can be served within their commitments.
In this section, we show that the stochastic first stage adds a second, independent source of difficulty.
Already the \emph{evaluation} of a given commitment vector, i.e.~the computation of the objective value of a fixed first-stage decision, is $\textsf{\#P}$-hard.
For the TSP-SC, \citet{schmidt2026optimal} prove the analogous statement for general travel times and customer-specific revenues and acceptance probabilities.
We sharpen this result, as Theorem~\ref{thm:complexity} holds under metric travel times and for customers with equal revenues, commitments and acceptance probabilities.

\begin{theorem} \label{thm:complexity}
Computing the expected revenue $\mathbb{E}_{F \mid x}[\mathrm{rev}(x,F)]$ of a given commitment vector $x$ is $\textsf{\#P}$-hard, even if there is a single vehicle, every request is for one person, all revenues are equal to one, all requests are announced the same commitment, and all customers accept it with the same probability.
\end{theorem}

\begin{proof}{Proof (sketch).}
The detailed proof is given in Appendix~\ref{app:complexity}. We reduce from $\#$\textsc{Knapsack}, the $\textsf{\#P}$-complete problem of counting the subsets of $m$ integer weights whose sum does not exceed a bound $L$~\citep{dyer1993mildly}. The weights become $n = m$ requests on a star around the depot, served by one vehicle under a common commitment.

For a fixed cardinality $k$, the commitment is chosen such that every set of at most $k - 1$ requests can be served, no set of more than $k$ requests can be served, and a set of exactly $k$ requests can be served if and only if its weight sum is at most $L$. The second-stage revenue of a realisation with $k$ accepting customers is therefore $k$ or $k - 1$, depending on whether its weight sum is at most $L$. With a common acceptance probability $p$, the expected revenue divided by $(1 - p)^n$ is a polynomial of degree $n$ in $p/(1-p)$, whose coefficient of degree $k$ determines the number of $k$-subsets with weight sum at most $L$. Evaluating the expected revenue for $n + 1$ distinct probabilities yields all coefficients. Repeating this with a separate instance for every $k$ gives the number of all subsets with weight sum at most $L$.
\end{proof}

On the instances of the proof, the second-stage revenue $\mathrm{rev}(x,F)$ itself is computable in polynomial time.
The hardness therefore stems from the expectation over the realisations alone.
 
\section{An exact realisation-based formulation} \label{sec:scenarioModel}
In this section, we derive a formulation of the \ac{DARPSC} that can be solved to proven optimality by standard mixed-integer programming solvers.
Section~\ref{sec:SCsecond} introduces the event-based representation of vehicle tours and builds on it the second-stage subproblem for each realisation.
Section~\ref{sec:SCoverall} restricts the commitments to integer times, computes the realisation probabilities exactly along a binary realisation tree, and assembles the overall model.

\subsection{Second stage: event-based realisation subproblems} \label{sec:SCsecond} \label{sec:eventGraph}

We first introduce the event-based representation of vehicle tours, which is adapted from the event-based DARP formulation of \citet{gaul2022event}.
The subproblems follow the location-augmented event-based formulation of \citet{gaul2025tight}, which states the service start times per location, and use the preprocessing of the same paper.

An \emph{event} is a $Q$-tuple $(v_1, \ldots, v_Q)$ with $v_1 \in P \cup D$ and $v_2, \ldots, v_Q \in R \cup \{0\}$, whose non-zero entries among $v_2, \ldots, v_Q$ are pairwise distinct and differ from the request of $v_1$.
It represents the moment at which a vehicle visits location $v_1$, either a pickup event ($v_1 = i^+$) at which customer~$i$ enters the vehicle or a delivery event ($v_1 = i^-$) at which customer~$i$ leaves the vehicle, while $v_2, \ldots, v_Q$ are the further customers on board during this visit.
To avoid symmetry, we require the entries $v_2, \ldots, v_Q$ to be sorted in decreasing order.
If fewer than $Q-1$ further requests are on board, the remaining entries are padded with zeros.
In addition, the tuple $(0,\ldots,0)$ represents the depot.
A tuple is only constructed as an event if its requests fit into the vehicle, i.e.~if $q_{v_1} + \sum_{h=2}^{Q} q_{v_h} \leq Q$.
Moreover, we only construct tuples that are compatible with the time windows.
Since the travel times satisfy the triangle inequality, a request $j$ among $v_2, \ldots, v_Q$ can be on board at location $v_1$ only at a time in $[e_{j^+} + t_{j^+ v_1}, \ell_{j^-} - t_{v_1 j^-}]$, and we discard the tuple if the intersection of these intervals with $[e_{v_1}, \ell_{v_1}]$ is empty.
This rule is applied while the tuples are enumerated, so that no tuple that fails it is ever generated.
Let $V$ be the set of all events constructed in this way.

Arcs represent possible transitions between two events.
Let $\mathcal{O}(v) \subseteq R$ be the set of requests on board when the vehicle leaves location $v_1$, i.e.~the non-zero entries among $v_2, \ldots, v_Q$ together with request~$i$ if $v_1 = i^+$ is a pickup location.
There is an arc from event $v$ to event $w$ if the visit represented by $w$ can directly follow the visit represented by $v$, namely (i)~a pickup arc with $w_1 = j^+$ for a request $j \notin \mathcal{O}(v)$, where $w_2, \ldots, w_Q$ represent exactly the requests in $\mathcal{O}(v)$, (ii)~a delivery arc with $w_1 = j^-$ for a request $j \in \mathcal{O}(v)$, where $w_2, \ldots, w_Q$ represent exactly the requests in $\mathcal{O}(v) \setminus \{j\}$, or (iii)~a return arc from a delivery event $v$ with $\mathcal{O}(v) = \emptyset$ to the depot event.
As $\mathcal{O}((0,\ldots,0)) = \emptyset$, the arcs leaving the depot event are the pickup arcs to the events $(j^+, 0, \ldots, 0)$, which start the tours.
Traversing an arc $(v,w)$ corresponds to driving from location $v_1$ to location $w_1$ with travel time $t_{v_1 w_1}$.
We denote the set of all arcs by $A$ and call $G = (V, A)$ the event graph.
As an example, let $Q = 3$ and consider two requests $1, 2 \in R$ with one passenger each.
On the path $(2^+,1,0) \rightarrow (2^-,1,0) \rightarrow (1^-,0,0) \rightarrow (0,0,0)$ of the event graph, customer~2 is picked up while customer~1 is on board, customer~2 is delivered first, then customer~1, and the empty vehicle returns to the depot.
For an event $v \in V$, let $\delta^{in}(v) = \{(w,v) \in A\}$ and $\delta^{out}(v) = \{(v,w) \in A\}$ be the sets of ingoing and outgoing arcs of $v$, respectively.

The event graph is then pruned further by the bound propagation of \citet{gaul2025tight}, which computes for every event $v \in V \setminus \{(0, \ldots, 0)\}$ a time window $[B^{LB}_v, B^{UB}_v] \subseteq [e_{v_1}, \ell_{v_1}]$ from the earliest preceding pickups and the latest succeeding deliveries and removes the events and arcs that occur in no tour that is feasible for some commitment vector.
Appendix~\ref{app:preprocessing} states the recursions.
From now on, $V$ and $A$ denote the pruned sets.

For every realisation $F \subseteq R$ with $F \neq \emptyset$, we add a subproblem.
We formulate it on the event graph $G = (V, A)$.
Let $V_F \subseteq V$ be the set of events that involve only requests in $F$, including the depot event, and let $A_F \subseteq A$ be the set of arcs of the event graph between events in $V_F$.
For $v \in V_F$, let $\delta^{in}_F(v)$ and $\delta^{out}_F(v)$ denote the sets of ingoing and outgoing arcs of $v$ in $A_F$, respectively.
Let $L_F = \{i^+, i^- : i \in F\}$ be the locations of the realisation, let $V_F(j) = \{v \in V_F : v_1 = j\}$ be the events of location $j \in L_F$, and let $A_F(j, j') = \{(v,w) \in A_F : v_1 = j, \, w_1 = j'\}$ be the arcs from location $j$ to location $j'$.

The binary variable $\xi^F_a$ equals 1 if arc $a \in A_F$ is used in realisation $F$, and the continuous variable $y^F_i \in [0,1]$ equals 1 if request $i \in F$ is served and 0 otherwise.
It takes binary values by Constraints~\eqref{eq:SC8}, so it does not need to be declared binary.
The continuous variable $B^F_j$ is the service start time at location $j \in L_F$.
The subproblem for realisation $F$ comprises the constraints
\begin{align} \label{eq:SC6}
& \sum_{a \in \delta^{in}_F(v)} \xi^F_a = \sum_{a \in \delta^{out}_F(v)} \xi^F_a & \forall v \in V_F \setminus \{(0, \ldots, 0)\} \\ \label{eq:SC7}
& \sum_{a \in \delta^{out}_F((0, \ldots, 0))} \xi^F_a \leq K & \\ \label{eq:SC8}
& \sum_{v \in V_F(i^+)} \; \sum_{a \in \delta^{in}_F(v)} \xi^F_a = y^F_i & \forall i \in F \\ \label{eq:SC9}
& \sum_{v \in V_F(i^-)} \; \sum_{a \in \delta^{in}_F(v)} \xi^F_a = y^F_i & \forall i \in F \\ \label{eq:SC10}
& B^F_{j'} \geq B^F_j + t_{j j'} - M_{j j'} \Bigl(1 - \sum_{a \in A_F(j, j')} \xi^F_a\Bigr) & \forall j, j' \in L_F : A_F(j, j') \neq \emptyset \\ \label{eq:SC11}
& B^F_j \geq \sum_{v \in V_F(j)} B^{LB}_v \sum_{a \in \delta^{in}_F(v)} \xi^F_a + \ell_j \, (1 - y^F_i) & \forall i \in F, \, j \in \{i^+, i^-\} \\ \label{eq:SC11b}
& B^F_j \leq \sum_{v \in V_F(j)} B^{UB}_v \sum_{a \in \delta^{in}_F(v)} \xi^F_a + \ell_j \, (1 - y^F_i) & \forall i \in F, \, j \in \{i^+, i^-\} \\ \label{eq:SC12}
& B^F_{i^-} \leq x_i + (\ell_{i^-} - e_{i^-}) \, (1 - y^F_i) & \forall i \in F \\ \label{eq:SCride}
& B^F_{i^-} - B^F_{i^+} \geq \sum_{(v,w) \in A_F : \, i \in \mathcal{O}(v)} \bar{t}_{vw} \, \xi^F_{(v,w)} & \forall i \in F
\end{align}

Constraints~\eqref{eq:SC6} are the flow conservation constraints, which imply that the depot event is balanced as well, and Constraint~\eqref{eq:SC7} limits the number of tours to the $K$ vehicles.
Constraints~\eqref{eq:SC8} and \eqref{eq:SC9} state that exactly one pickup event and exactly one delivery event of request~$i$ are visited if and only if the request is served.
As the on-board set is empty at the depot event and changes only by the pickup or delivery of a request, both events lie on the same tour in this order.
Constraints~\eqref{eq:SC8} and \eqref{eq:SC9} also exclude that a request is picked up again after its delivery, which the event graph alone permits.
Constraints~\eqref{eq:SC10} propagate the service start times along the used arcs, where $M_{jj'} = \max\{0, \ell_j + t_{jj'} - e_{j'}\}$ \citep{schulz2024using}.
As at most one event of a location is visited, at most one arc of $A_F(j, j')$ is used, and the sum selects it.
No time constraint is needed for arcs leaving the depot event, as $e_{i^+} = r_i \geq t_{0,i^+}$ by assumption, and none for arcs entering the depot event, as there is no return deadline.
Since $t_{ij} \geq 1$, Constraints~\eqref{eq:SC10} also exclude cycles of used arcs that avoid the depot event.
Constraints~\eqref{eq:SC11} and \eqref{eq:SC11b} bound the service start time of a served location by the propagated window of its visited event and fix the time variable of an unserved location at its window end $\ell_j$, which keeps the big-$M$ terms of Constraints~\eqref{eq:SC10} valid.
Constraints~\eqref{eq:SC12} link the two stages.
If request~$i$ is served, its delivery may not start after the announced commitment $x_i$, and otherwise the constraint is redundant.
Constraints~\eqref{eq:SCride} are the ride-time inequalities of \citet{golak2026ride} in their strengthened form with $\bar{t}_{vw} = \max\{t_{v_1 w_1}, B^{LB}_w - B^{UB}_v\}$, where $[B^{LB}_v, B^{UB}_v]$ is the time window of event $v$ from Appendix~\ref{app:preprocessing}.
They bound the ride time of a served request from below by the travel and forced waiting times of the arcs on which it is on board.
For an unserved request, no such arc is used, and they hold as the parked times satisfy $B^F_{i^-} - B^F_{i^+} = \ell_{i^-} - \ell_{i^+} = \tau_i \geq 0$.
We further add the infeasible-path, vehicle-sharing and customer-incompatibility inequalities of \citet[][Inequalities~11 and 13--17]{gaul2025tight} to each subproblem, restricted to the arcs in $A_F$.

\subsection{First stage: commitments and realisation probabilities} \label{sec:SCoverall} \label{sec:SCfirst}

We first show that the commitments can be restricted to a finite set of integer points in time without loss of optimality.
Since the request times and travel times are integer, the earliest times $e_{i^+} = r_i$ and $e_{i^-} = r_i + \tau_i$ are integer as well, while $\ell_{i^-} = e_{i^-} + 1/s_i$ may be fractional.
Let $\mathcal{T}_i = \{e_{i^-}, e_{i^-} + 1, \ldots, \floor{\ell_{i^-}}\}$ be the set of integer points in the delivery time window of request~$i \in R$.

\begin{lemma} \label{lem:intCommit}
There is an optimal solution of the \ac{DARPSC} with $x_i \in \mathcal{T}_i$ for all $i \in R$.
In particular, the supremum of the expected revenue is attained.
\end{lemma}

\begin{proof}{Proof.}
Consider an arbitrary commitment vector $x \in \mathcal{X}$.
Since $e_{i^-}$ is integer and $e_{i^-} \leq x_i \leq \ell_{i^-}$, we have $\floor{x_i} \in \mathcal{T}_i$ for all $i \in R$.
We show that replacing any single entry $x_i$ by $\floor{x_i}$ does not decrease the expected revenue.
Applying this replacement successively for all $i \in R$ and observing that there are only finitely many integer commitment vectors then proves the claim.
Rounding a commitment down does not reduce the second-stage revenue of any realisation.
Rescheduling every tour as early as possible yields integer service start times, as the request times and the travel times are integer, so every served set that is feasible for $x_i$ remains feasible for $\floor{x_i}$.
As a tighter commitment cannot increase the revenue either, the second-stage revenue of every realisation is unchanged.
As $\floor{x_i} \leq x_i$, every customer who accepts $x_i$ also accepts $\floor{x_i}$, so for every outcome of the patiences the realisation under the rounded vector contains the realisation under $x$.
An additional accepting customer never decreases the second-stage revenue, as the provider may reject them, and the second-stage revenue of every realisation is unchanged by the first step, so the expected revenue does not decrease.\nobreak\Halmos
\end{proof}

We introduce binary variables $c_{it}$ for $i \in R$ and $t \in \mathcal{T}_i$, where $c_{it} = 1$ indicates that the provider announces the commitment $x_i = t$.
Each customer receives exactly one commitment:
\begin{align} \label{eq:SC1}
&\sum_{t \in \mathcal{T}_i} c_{it} = 1 & \forall i \in R
\end{align}
Accordingly, the commitment in Constraints~\eqref{eq:SC12} is $x_i = \sum_{t \in \mathcal{T}_i} t \, c_{it}$.
Given the commitments, customer~$i$ accepts with probability $p_i(x_i) = \sum_{t \in \mathcal{T}_i} p_i(t) \, c_{it}$, which is linear in the $c$ variables, as the values $p_i(t)$ are constants.

The probability of realisation $F \subseteq R$ is $\mathbb{P}(F \mid x) = \prod_{i \in F} p_i(x_i) \prod_{i \in R \setminus F} \bigl(1 - p_i(x_i)\bigr)$, a product of $n$ factors that are each linear in $c$.
We compute these products along a binary realisation tree over the requests.
Write $[k] = \{1, \ldots, k\}$ with $[0] = \emptyset$.
For $k = 0, \ldots, n$ and $H \subseteq [k]$, the continuous variable $\pi^k_H \in [0,1]$ represents the probability that, among the first $k$ requests, exactly those in $H$ accept their offers.
The desired realisation probabilities are then $\mathbb{P}(F \mid x) = \pi^n_F$ for $F \subseteq R$.
The tree is initialised by
\begin{align} \label{eq:SC2}
& \pi^0_{\emptyset} = 1
\end{align}
and follows, for $k \in [n]$ and $H \subseteq [k-1]$, the recursion $\pi^k_{H \cup \{k\}} = p_k(x_k) \cdot \pi^{k-1}_H$ and $\pi^k_H = \pi^{k-1}_H - \pi^k_{H \cup \{k\}}$.
The former contains the products $c_{kt} \cdot \pi^{k-1}_H$ of a binary and a continuous variable, which we linearise exactly with auxiliary variables $u^k_{H,t} \in [0,1]$:
\begin{align} \label{eq:SC3}
& u^k_{H,t} \leq c_{kt}, \quad u^k_{H,t} \leq \pi^{k-1}_H, \quad u^k_{H,t} \geq \pi^{k-1}_H - (1 - c_{kt}) & \forall k \in [n], H \subseteq [k-1], t \in \mathcal{T}_k \\ \label{eq:SC4}
& \pi^k_{H \cup \{k\}} = \sum_{t \in \mathcal{T}_k} p_k(t) \, u^k_{H,t} & \forall k \in [n], H \subseteq [k-1] \\ \label{eq:SC5}
& \pi^k_H = \pi^{k-1}_H - \pi^k_{H \cup \{k\}} & \forall k \in [n], H \subseteq [k-1]
\end{align}
For binary $c_{kt}$, Constraints~\eqref{eq:SC3} enforce $u^k_{H,t} = c_{kt} \cdot \pi^{k-1}_H$ exactly, so a straightforward induction over $k$ yields $\pi^n_F = \mathbb{P}(F \mid x)$ for all $F \subseteq R$.

\begin{sloppypar}
The objective weights the revenue of the customers served in each realisation by the probability of the realisation, $\sum_{F \neq \emptyset} \pi^n_F \sum_{i \in F} a_i \, y^F_i$.
For fixed commitments, its maximum over the subproblems is the expected revenue $\mathbb{E}_{F \mid x}[\mathrm{rev}(x,F)]$.
The objective contains the products $\pi^n_F \, y^F_i$, which we replace by variables $g^F_i \in [0,1]$ with $g^F_i \leq \pi^n_F$ and $g^F_i \leq y^F_i$ for all $\emptyset \neq F \subseteq R$ and $i \in F$.
The \emph{realisation-based formulation} maximises $\sum_{F \neq \emptyset} \sum_{i \in F} a_i \, g^F_i$ subject to these inequalities and Constraints~\eqref{eq:SC6}--\eqref{eq:SC5}, where $x_i = \sum_{t \in \mathcal{T}_i} t \, c_{it}$ in Constraints~\eqref{eq:SC12}.
\end{sloppypar}

\begin{theorem} \label{thm:SCexact}
The realisation-based formulation is a mixed-integer linear program with $O\bigl(2^n (n^{Q+1} + \bar{T})\bigr)$ variables and constraints for fixed vehicle capacity $Q \geq 2$, where $\bar{T} = \max_{i \in R} |\mathcal{T}_i|$, and its optimal value equals the optimal value of the \ac{DARPSC}.
\end{theorem}

\begin{proof}{Proof.}
All constraints are linear, so the model is a mixed-integer linear program.
Its size follows from three observations.
The realisation tree comprises $\sum_{k=0}^{n} 2^k = 2^{n+1} - 1$ nodes with $O(\bar{T})$ variables and constraints each in \eqref{eq:SC2}--\eqref{eq:SC5}.
There are $2^n - 1$ subproblems with $O(|V| + |A|)$ variables and constraints each in \eqref{eq:SC6}--\eqref{eq:SCride}, where $|V| = O(n^Q)$, as an event consists of a location and at most $Q-1$ further requests, and $|A| = O(n^{Q+1})$, as every event has $O(n)$ outgoing arcs.
Constraints~\eqref{eq:SC10} comprise at most one constraint per arc and Constraints~\eqref{eq:SC11}--\eqref{eq:SCride} $O(n)$ constraints.
The valid inequalities add $O(|A| + n^3)$ constraints per subproblem, namely $O(|A|)$ infeasible-path, $O(n^2)$ vehicle-sharing and $O(n^3)$ lifted vehicle-sharing and customer-incompatibility inequalities, which is $O(n^{Q+1})$ for $Q \geq 2$, and the linearisation of the objective adds $O(2^n n)$ variables and constraints.

By Lemma~\ref{lem:intCommit}, it suffices to optimise over commitment vectors with $x_i \in \mathcal{T}_i$, which Constraints~\eqref{eq:SC1} encode.
For fixed binary $c$, we have $\pi^n_F = \mathbb{P}(F \mid x)$ as shown above, the subproblems are independent, and the linearisation of the objective is exact.
It remains to show that the maximum of $\sum_{i \in F} a_i \, y^F_i$ over the subproblem of $F$ equals $\mathrm{rev}(x, F)$.
In a feasible solution, the used arcs form at most $K$ depot-to-depot paths that visit every location at most once by Constraints~\eqref{eq:SC6}--\eqref{eq:SC9}, as Constraints~\eqref{eq:SC10} and $t_{ij} \geq 1$ exclude cycles that avoid the depot event, and each path is a feasible tour by the construction of the events and Constraints~\eqref{eq:SC10}--\eqref{eq:SC12}.
Conversely, a second-stage solution for $x$ and $F$ uses only events in $V_F$ and arcs in $A_F$, as the pruning removes none that occurs in a feasible tour, and the corresponding values of $\xi^F$, $y^F$ and $B^F$, with $B^F_j = \ell_j$ for the unserved locations, satisfy Constraints~\eqref{eq:SC6}--\eqref{eq:SCride} and the valid inequalities.
Hence the optimal objective value is the maximum of $\sum_{F \subseteq R} \mathbb{P}(F \mid x) \, \mathrm{rev}(x, F)$ over $\prod_{i \in R} \mathcal{T}_i$, which is the optimal value of the \ac{DARPSC} by Lemma~\ref{lem:intCommit}.\nobreak\Halmos
\end{proof}

\section{Heuristics} \label{sec:heuristics}
This section presents two heuristics, an a-priori formulation, which plans one routing and commits to its planned arrival times, and a sample average approximation, which replaces the realisations by sampled scenarios.

\subsection{An a-priori formulation} \label{sec:model}

The a-priori formulation plans one set of tours on the event graph before the customers decide, skips the customers who decline and commits to the planned arrival times, in the spirit of a-priori optimisation~\citep{jaillet1988priori,bertsimas1990priori}.
By the triangle inequality, skipping a customer never delays the others, so the planned tours serve every realisation within the commitments.
The formulation is exact for the variant of the \ac{DARPSC} in which the provider decides whom to offer the service but must serve every customer who accepts, as the commitments must then be met even if all of them accept.
The difference between its optimal value and that of the realisation-based formulation is therefore the value of the provider's right to reject accepting customers.
Section~\ref{sec:APproblem} states the problem solved by the model and Section~\ref{sec:APmodel} the model on the event graph.

\subsubsection{The a-priori problem} \label{sec:APproblem}

An \emph{a-priori plan} consists of a set $I \subseteq R$ of \emph{included} requests and at most $K$ tours that together serve exactly the requests in $I$, respect the vehicle capacity and the precedence of pickups over deliveries, and are scheduled within the time windows.
We write $B_{i^-}$ for the planned arrival time at the delivery location of request $i \in I$.
Every a-priori plan defines a solution of the \ac{DARPSC}.
The provider announces the commitments $x_i = B_{i^-}$ for $i \in I$ and $x_i = \ell_{i^-}$ for $i \in R \setminus I$, and in every realisation $F$, it drives the planned tours and skips the requests in $I \setminus F$.
As argued above, every accepting customer is then served within its commitment, while the customers outside $I$, and those in $I$ with $B_{i^-} = \ell_{i^-}$, accept with probability zero.
Since $B_{i^-} \in [e_{i^-}, \ell_{i^-}]$, Eq.~\eqref{eq:paf} yields the expected revenue of the plan
\begin{equation} \label{eq:APobj}
\sum_{i \in I} a_i \, p_i(B_{i^-}) = \sum_{i \in I} a_i \bigl(1 + s_i e_{i^-}\bigr) - \sum_{i \in I} \omega_i B_{i^-} \quad \text{with} \quad \omega_i = a_i s_i .
\end{equation}
This value equals the expected revenue $\mathbb{E}_{F \mid x}[\mathrm{rev}(x,F)]$ of the commitment vector $x$ in Eq.~\eqref{eq:darp1stage}, as only customers in $I$ accept and the planned tours serve every realisation completely.
We call the problem of maximising Eq.~\eqref{eq:APobj} over all a-priori plans the \emph{a-priori problem}, and a plan that attains this maximum an \emph{optimal a-priori plan}.

As the first sum in Eq.~\eqref{eq:APobj} is constant for a fixed set $I$ of included requests, a plan maximises the expected revenue for this set if and only if it minimises the weighted sum $\sum_{i \in I} \omega_i B_{i^-}$ of the delivery times.
As $\omega_i \geq 0$, we may therefore assume that every tour is scheduled as early as possible, i.e.~every location is served at the later of the arrival time and the beginning of its time window.
Since the request times and the travel times are integer, all service start times of such a plan are integer.

\subsubsection{The model} \label{sec:APmodel}

We formulate the a-priori problem on the event graph $G = (V, A)$ of Section~\ref{sec:eventGraph}.
Let $\xi_a$ be the binary variable that is 1 if arc $a \in A$ is used and 0 otherwise, $y_i$ the variable that is 1 if request~$i$ is included in a tour and 0 otherwise, and $B_j$ the service start time at location $j \in P \cup D$ if all customers accept.
For an included request, $B_{i^-}$ is its commitment.
For an event $v \in V$, let $\delta^{in}(v)$ and $\delta^{out}(v)$ be the sets of its ingoing and outgoing arcs in $A$.
For locations $j, j' \in P \cup D$, let $A(j, j') = \{(v,w) \in A : v_1 = j, \, w_1 = j'\}$ be the arcs from location $j$ to location $j'$.
By Eq.~\eqref{eq:APobj}, the a-priori problem reads
\begin{equation} \label{eq:obj}
\max \sum_{i \in R} a_i \bigl(1 - s_i (B_{i^-} - e_{i^-})\bigr)
\end{equation}
subject to
\begin{align} \label{eq:NB1}
    &\sum_{a \in \delta^{in}(v)} \xi_a - \sum_{a \in \delta^{out}(v)} \xi_a = 0 & \forall v \in V \setminus \{(0,\ldots,0)\} \\ \label{eq:NB2}
    &\sum_{a \in \delta^{out}((0,\ldots,0))} \xi_a \leq K & \\ \label{eq:NB3}
    &\sum_{v \in V : v_1 = j} \; \sum_{a \in \delta^{in}(v)} \xi_a = y_i & \forall i \in R, \; j \in \{i^+, i^-\} \\ \label{eq:NB4}
    &B_{j'} \geq B_j + t_{j j'} - M_{j j'} \Bigl(1 - \sum_{a \in A(j, j')} \xi_a\Bigr) & \forall j, j' \in P \cup D : A(j, j') \neq \emptyset \\ \label{eq:NB7}
    &e_{i^+} + (\ell_{i^+} - e_{i^+}) \, (1 - y_i) \leq B_{i^+} \leq \ell_{i^+} & \forall i \in R \\ \label{eq:NB8}
    &e_{i^-} + (\ell_{i^-} - e_{i^-}) \, (1 - y_i) \leq B_{i^-} \leq \ell_{i^-} & \forall i \in R \\ \label{eq:NBride}
    &B_{i^-} - B_{i^+} \geq \sum_{(v,w) \in A : \, i \in \mathcal{O}(v)} \bar{t}_{vw} \, \xi_{(v,w)} & \forall i \in R \\ \label{eq:NB12}
    &\xi_a \in \{0,1\} & \forall a \in A \\ \label{eq:NB13}
    &0 \leq y_i \leq 1 & \forall i \in R
\end{align}
with $M_{j j'} = \max\{0, \ell_j + t_{j j'} - e_{j'}\}$.
We refer to this model as the \emph{a-priori formulation}.

Objective function~\eqref{eq:obj} is the expected revenue~\eqref{eq:APobj} of the plan.
An included request~$i$ is delivered at $B_{i^-} \in [e_{i^-}, \ell_{i^-}]$ and its customer accepts with probability $p_i(B_{i^-}) = 1 - s_i (B_{i^-} - e_{i^-})$, while Constraints~\eqref{eq:NB8} fix $B_{i^-} = \ell_{i^-}$ for a request that is not included, so that its term vanishes.
Constraints~\eqref{eq:NB1} are the flow conservation constraints at the events, which imply that the depot event is balanced as well, and Constraint~\eqref{eq:NB2} limits the number of tours to the $K$ vehicles.
Constraints~\eqref{eq:NB3} state that exactly one pickup event and exactly one delivery event of request~$i$ are visited if the request is included and none otherwise.
As the on-board set is empty at the depot event and changes only by the pickup or delivery of a request, both events lie on the same tour in this order, and Constraints~\eqref{eq:NB3} exclude a second pickup after the delivery, which the event graph alone permits.
Constraints~\eqref{eq:NB4} propagate the service start times along the used arcs and allow waiting.
As at most one event of every location is visited, one time variable per location suffices, at most one arc of $A(j, j')$ is used, and the sum selects it.
Since $t_{ij} \geq 1$, Constraints~\eqref{eq:NB4} also exclude cycles of used arcs that avoid the depot event, as the service start times would have to increase strictly along such a cycle.
No time constraint is needed for the arcs leaving the depot event, as $e_{i^+} = r_i \geq t_{0,i^+}$ by assumption, and none for the arcs entering it, as there is no return deadline.
Constraints~\eqref{eq:NB7} and \eqref{eq:NB8} enforce the time windows and fix the service start times at both locations of a request that is not included at the ends of their time windows.
Constraints~\eqref{eq:NBride} are the strengthened ride-time inequalities of \citet{golak2026ride} with the coefficients $\bar{t}_{vw}$ of Section~\ref{sec:SCsecond}, and they remain valid for a request that is not included, as for an unserved request there.
Constraints~\eqref{eq:NB12} and \eqref{eq:NB13} are the binary and the domain constraints.
The variables $y_i$ take binary values because of Constraints~\eqref{eq:NB3}.
In the computational study, we solve the a-priori formulation with the valid inequalities of Appendix~\ref{app:tight}, which transfer the time windows of the events to the service start times $B_j$ and leave the optimal value unchanged.

\begin{theorem} \label{thm:APexact}
The a-priori formulation is a mixed-integer linear program with $O\bigl(n^{Q+1}\bigr)$ variables and constraints for fixed vehicle capacity $Q$, and its optimal value equals the optimal value of the a-priori problem.
\end{theorem}

\begin{proof}{Proof.}
All constraints are linear, so the model is a mixed-integer linear program.
It has $|A| + 3n$ variables and at most $|V| + |A| + 5n$ constraints, where $|V| = O(n^Q)$ and $|A| = O(n^{Q+1})$ as in Theorem~\ref{thm:SCexact}.

Consider a feasible solution of the model.
By Constraints~\eqref{eq:NB1}, the used arcs decompose into closed walks, and by Constraints~\eqref{eq:NB4} and $t_{ij} \geq 1$ every closed walk passes the depot event, so Constraint~\eqref{eq:NB2} bounds the number of walks by $K$.
Constraints~\eqref{eq:NB3} visit exactly one pickup and one delivery event of every included request and none of the others.
As the on-board set is empty at the depot event and changes only by the pickup or delivery of a request, the walks are tours in which every included request is picked up before it is delivered and that respect the capacity by construction of the events.
Constraints~\eqref{eq:NB4}, \eqref{eq:NB7} and \eqref{eq:NB8} make the $B_j$ a schedule of these tours that respects the request times and the time windows, and a vehicle leaves the depot for its first pickup $j$ at time $B_j - t_{0,j} \geq e_j - t_{0,j} \geq 0$, so the solution is an a-priori plan whose expected revenue~\eqref{eq:APobj} equals the objective value.
Conversely, the tours of an optimal a-priori plan are feasible for the commitment vector that the plan induces, so they are paths in the event graph, as the construction rules and the pruning of Section~\ref{sec:eventGraph} remove only events and arcs that occur in no such tour.
Setting $\xi_a = 1$ on these arcs, $y_i = 1$ and $B_j$ to the planned service start times for the included requests, and $y_i = 0$ and $B_{j} = \ell_{j}$ for the locations of the other requests yields a feasible solution with the value of the plan.
In particular, Constraints~\eqref{eq:NB4} hold for the location pairs without a used arc, as $B_j \leq \ell_j$ gives $B_j + t_{j j'} - M_{j j'} \leq e_{j'} \leq B_{j'}$, and Constraints~\eqref{eq:NBride} hold by the argument given after the model.\nobreak\Halmos
\end{proof}

\subsection{A sample average approximation} \label{sec:saa}
In this section we design a sample average approximation~\citep{kleywegt2002sample} for the \ac{DARPSC}.
It replaces the expected revenue by the average over a random sample of $N$ scenarios and solves the resulting deterministic problem, which contains one copy of the second-stage subproblem of Section~\ref{sec:SCsecond} per scenario instead of one per realisation.

The realisations cannot be sampled directly, as their distribution depends on the commitments, whereas the patience $\theta_i$ of a customer does not.
Customer~$i$ accepts the commitment $x_i$ if and only if $x_i \leq \theta_i$, where the patience $\theta_i$ is uniformly distributed on $[e_{i^-}, \ell_{i^-}]$ and does not depend on $x$.
Since the commitments lie on the grid $\mathcal{T}_i$, customer~$i$ accepts $x_i \in \mathcal{T}_i$ if and only if $x_i \leq \floor{\theta_i}$, and $\floor{\theta_i} \in \mathcal{T}_i$ satisfies $\mathbb{P}(\floor{\theta_i} \geq t) = p_i(t)$ for all $t \in \mathcal{T}_i$.
We therefore work with the rounded patience $\vartheta_i = \floor{\theta_i}$ and call $\vartheta = (\vartheta_i)_{i \in R}$ a \emph{scenario}.
It is sampled as
\begin{equation} \label{eq:patience}
\vartheta_i = \max \{ t \in \mathcal{T}_i : p_i(t) \geq U_i \}
\end{equation}
with $U_i$ uniformly distributed on $[0, 1]$, since $U_i \leq p_i(t)$ if and only if $t \leq \ell_{i^-} - U_i / s_i$, and $\ell_{i^-} - U_i / s_i$ is uniformly distributed on $[e_{i^-}, \ell_{i^-}]$.
For a commitment vector $x$ on the grid, the realisation is $F(x, \vartheta) = \{i \in R : x_i \leq \vartheta_i\}$, and the expected revenue in Eq.~\eqref{eq:darp1stage} equals $\mathbb{E}_{\vartheta}\bigl[\mathrm{rev}(x, F(x, \vartheta))\bigr]$, an expectation over a distribution that does not depend on $x$.

The approximation replaces this expectation by the average over $N$ independent scenarios $\vartheta^1, \ldots, \vartheta^N$ and solves
\begin{equation} \label{eq:saa}
\max \Bigl\{ \frac{1}{N} \sum_{\nu=1}^{N} \mathrm{rev}\bigl(x, F(x, \vartheta^\nu)\bigr) : x_i \in \mathcal{T}_i \text{ for all } i \in R \Bigr\} .
\end{equation}
We formulate Problem~\eqref{eq:saa} as a mixed-integer linear program built from the components of the realisation-based formulation of Section~\ref{sec:scenarioModel}.
The commitments are encoded as in Section~\ref{sec:SCfirst} by the binaries $c_{it}$ with Constraints~\eqref{eq:SC1}, where $c_{it} = 1$ announces $x_i = t$.
The model is a single mixed-integer program whose $N$ scenario copies are coupled only through these shared commitment variables, so the scenarios are not solved separately.
For every scenario $\nu \in [N]$, we add a copy of the subproblem~\eqref{eq:SC6}--\eqref{eq:SCride}.
Specifically, the copy is the subproblem for $F = R$ with variables $\xi^\nu_a$, $y^\nu_i$ and $B^\nu_j$, with the commitment $x_i = \sum_{t \in \mathcal{T}_i} t \, c_{it}$ in Constraints~\eqref{eq:SC12}, and with the acceptance link
\begin{equation} \label{eq:SAAacc}
y^\nu_i \leq \sum_{t \in \mathcal{T}_i : \, t \leq \vartheta^\nu_i} c_{it} \qquad \forall i \in R, \; \nu \in [N] .
\end{equation}
We maximise $\frac{1}{N} \sum_{\nu \in [N]} \sum_{i \in R} a_i \, y^\nu_i$.
Constraints~\eqref{eq:SAAacc} state that a customer can be served in scenario $\nu$ only if the announced commitment does not exceed the customer's patience in this scenario.
For fixed binary $c$, they fix $y^\nu_i = 0$ for the customers who decline in scenario $\nu$, so the copy reduces to the subproblem for the realisation $F(x, \vartheta^\nu)$ and its optimal value is $\mathrm{rev}(x, F(x, \vartheta^\nu))$ by the proof of Theorem~\ref{thm:SCexact}.
Hence, the optimal value of the model equals the optimal value of Problem~\eqref{eq:saa}.
The model has $O\bigl(N n^{Q+1} + n \bar{T}\bigr)$ variables and constraints for fixed $Q$, in the notation of Theorem~\ref{thm:SCexact}.

Three standard properties of the sample average approximation apply, because Problem~\eqref{eq:saa} has finitely many feasible commitment vectors, among them an optimal solution of the \ac{DARPSC} by Lemma~\ref{lem:intCommit}, and the revenues are bounded.
First, for a fixed commitment vector the average over an independent sample is an unbiased estimate of its expected revenue, whereas the in-sample value of an optimal solution $\hat{x}$ of Problem~\eqref{eq:saa} is biased upwards.
The expected revenue of $\hat{x}$ is a lower bound on the optimal value of the \ac{DARPSC}.
We compute it exactly with the second stage of Section~\ref{sec:scenarioModel} when $n$ is small and estimate it by an independent sample otherwise.
Second, the optimal value $\hat{v}_N$ of Problem~\eqref{eq:saa} overestimates the optimal value $v^\ast$ of the \ac{DARPSC} in expectation.
For $M$ independent samples of size $N$ with optimal values of mean $\bar{v}_N$ and standard deviation $\sigma_N$, the value $\bar{v}_N + t_{0.95, M-1} \, \sigma_N / \sqrt{M}$ is therefore an approximate $95\,\%$ upper confidence limit on $v^\ast$, where $t_{0.95, M-1}$ is the quantile of the $t$ distribution with $M - 1$ degrees of freedom.
If a sample problem is not solved to optimality, the bound of the solver replaces its optimal value, which keeps the limit valid.
The difference between this limit and the expected revenue of the best known commitment vector bounds the optimality gap of the latter~\citep{kleywegt2002sample}.
Third, the probability that an optimal solution of Problem~\eqref{eq:saa} is optimal for the \ac{DARPSC} tends to one exponentially fast in $N$~\citep{kleywegt2002sample}.

\section{Computational study} \label{sec:computationFull}
This section presents the computational study, which addresses three questions.
First, how do the realisation-based formulation, the a-priori formulation and the sample average approximation compare in running time and in the expected revenue of their commitments, and up to which instance sizes can each of them be used?
Second, which \emph{service rate}, i.e.~which share of the accepting customers, do the commitments of the three methods actually serve, and how do service rate and expected revenue trade off against each other?
Third, how much expected revenue do \emph{simple commitment rules}, i.e.~a uniform detour allowance for every customer, lose against the optimised commitments of the three methods, and how does this loss depend on the load of the fleet?
Section~\ref{sec:setupFull} describes the instances and the computational environment, and Sections~\ref{sec:RQ1}, \ref{sec:RQ2} and \ref{sec:RQ3} address the three questions in this order.

\subsection{Manhattan taxi instances and experimental setup} \label{sec:setupFull}

Our instances are derived from the trip records of the yellow taxis of New York City\footnote{\url{https://www.nyc.gov/site/tlc/about/tlc-trip-record-data.page}. The records up to June 2016 contain the pickup and drop-off coordinates, later months only taxi zones. We use the copy of the 2016 records on the NYC Open Data portal, \url{https://data.cityofnewyork.us/d/uacg-pexx}.}.
We use the 381\,578 trips that started on Wednesday, 8 June 2016, with their pickup and drop-off coordinates, passenger counts, fares and recorded durations.
A trip is eligible as a request if it has valid coordinates, starts and ends in the core of Manhattan south of 96th Street, carries one to three passengers, lasts between one and 120 minutes, has end points at least 300 metres apart in the Manhattan metric and has a positive fare.
An instance with $n$ requests draws $n$ eligible trips uniformly without replacement from those that start within a time slice of 20, 40 or 80 minutes from 08:00.
For a given seed, the instance with $n$ requests contains the requests of every smaller instance of the same class, up to the uniform shift of the request times introduced below.

The depot is placed at Pennsylvania Station in Midtown Manhattan.
All coordinates are projected to the New York state plane and expressed in kilometres relative to the depot.
Travel times follow from the Manhattan distance between two locations and a speed of $12.6$ kilometres per hour, rounded up to full minutes.
In the data, the Manhattan distance matches the recorded odometer distance closely (median ratio $0.99$), and $12.6$ kilometres per hour is the median speed.
The request time $r_i$ is the minute of the recorded pickup within the slice, shifted by a uniform offset per instance, namely the smallest number of minutes such that every pickup can be reached in time from the depot.
The vehicles may thus leave the depot before the slice starts, and the offset has a median of 20 minutes.
The revenue $a_i$ is the recorded fare in US dollars, and the demand $q_i$ is the recorded number of passengers.
The length of the acceptance window is proportional to the direct ride time, i.e.~$1/s_i = \lceil \alpha \tau_i \rceil$ with a tolerance factor $\alpha > 0$, so that $\ell_{i^-} = e_{i^-} + \lceil \alpha \tau_i \rceil$.
We use $\alpha = 1$ in the main study, and Appendix~\ref{app:sens} repeats the comparison of the methods with $\alpha = 0.5$ and $\alpha = 2$.
Over the distinct sampled requests, the direct ride time has a median of 11 minutes with a tenth and a ninetieth percentile of 5 and 27 minutes, the fare has a median of 9 dollars with percentiles of 5 and 17 dollars, the ride from the depot to the pickup takes 14 minutes in the median, and 84\,\% of the requests comprise a single passenger.

We use three instance classes that differ in the slice length and in the fleet.
The \emph{small} class combines $n \in \{4, 5, 6\}$ requests from the 20-minute slice with $K \in \{1, 2, 3\}$ vehicles of capacity $Q = 3$.
The \emph{medium} class combines $n \in \{8, 10, 12, 15\}$ requests from the 40-minute slice with $K \in \{2, 3\}$ vehicles of capacity $Q \in \{3, 6\}$.
The \emph{large} class combines $n \in \{20, 30, 50\}$ requests from the 80-minute slice with $K \in \{3, 5\}$ vehicles of capacity $Q = 6$.
Every combination is instantiated with ten random seeds, which gives 90, 160 and 60 instances, 310 in total.

In the tables, the realisation-based formulation is denoted exact, the a-priori formulation AP and the sample average approximation SAA, which uses $N = 100$ or $N = 25$ patience scenarios.
Every commitment vector is evaluated with the second stage of the realisation-based formulation, exactly by enumeration if at most $16$ customers have an acceptance probability strictly between zero and one, and otherwise by a Monte Carlo estimate over $200$ independent patience scenarios that are shared by all methods.

All models are implemented in Python~3.12 and solved with Gurobi 13.0.2 on nodes of the Hummel-2 cluster of the University of Hamburg (AMD EPYC 9654).
Every solve uses a single thread.
The time limit is five hours for every solve of every model, and the memory of a solve is limited to 3.5\,GB, or 7\,GB for the realisation-based formulation with twelve requests.

\subsection{Comparison of the three methods} \label{sec:RQ1}

We solve every instance with the three methods and evaluate the resulting commitments with the common second stage.
Table~\ref{tab:rq1solve} reports, for every class and number of requests, the share of instances on which the realisation-based formulation proves optimality within the time limit and its remaining gap, the share of instances on which the a-priori formulation and the sample average approximation solve their models within the time limit, and the mean solve times.
Table~\ref{tab:exactsize} lists the size of the realisation-based formulation and the outcome of its solves for every number of requests, fleet size and vehicle capacity.
Table~\ref{tab:rq1quality} reports the expected revenue of the commitments relative to the \emph{best known value} of the instance, the largest expected revenue of any commitment vector computed in this study without a service requirement, which is the exact optimum where the realisation-based formulation proves it.
Table~\ref{tab:saaNquality} varies the sample size $N$ of the sample average approximation over five independent scenario batches.

The realisation-based formulation proves optimality on all instances with four and five requests, on 53\,\% with six and 10\,\% with eight, and from ten requests on its gap after five hours exceeds 60\,\%.
Table~\ref{tab:exactsize} shows the cause.
The number of subproblems doubles with every request, and at twelve requests the model has more than 250\,000 variables and exhausts the memory on a quarter of the instances.
In addition, the linear relaxation is weak, with a root bound of 94 to 98\,\% of the total revenue of all requests.
As already the evaluation of one commitment vector is $\textsf{\#P}$-hard by Theorem~\ref{thm:complexity}, we do not expect an exact method to reach substantially larger instances, as the number of subproblems grows exponentially.
The a-priori formulation solves every instance, those with 50 requests in 21 seconds on average, at a loss of 1.2 to 5.9\,\% against the best known value.
The sample average approximation with $N = 100$ is the best heuristic up to 30 requests, within 0.5\,\% of the best known value up to 20 requests and within 0.9\,\% at 30.
At 50 requests neither sample size is solved within the time limit, and the incumbents with $N = 25$ are ahead, 98.4 against 89.5\,\%.
The larger sample pays only as long as the model is solved: with 30 requests the quality in Table~\ref{tab:saaNquality} is flat between $N = 50$ and $N = 100$ and falls to 97.7\,\% at $N = 200$, where 29\,\% of the solves end optimal, and with 50 requests it falls beyond $N = 30$.

The last three columns of Table~\ref{tab:saaNquality} report the statistical optimality gap with $M = 5$ scenario batches at the sample size $N^\ast$, the largest one at which all batches of the row are solved, or the one with the most solved batches if there is none.
The gap is the mean bound of the batches minus the best known value, and the limit is its 95\,\% confidence limit, both as means over the instances of a row.
Up to 20 requests the best known values are on average within 0.6\,\% of the upper bound and within 1.2\,\% of its 95\,\% confidence limit.
At 30 requests the limit is 4.6\,\%, and at 50 requests, where on average 2.3 of the five batches are solved even at $N^\ast = 10$ and the bounds of the solver enter, it is 7.8\,\%.

\begin{table}[htbp]
\centering
\scriptsize
\setlength{\tabcolsep}{3pt}
\begin{tabular}{lc@{\hspace{9pt}}ccc@{\hspace{9pt}}cc@{\hspace{9pt}}cc@{\hspace{9pt}}cc}
\toprule
class & $n$ & \multicolumn{3}{c}{exact} & \multicolumn{2}{c}{AP} & \multicolumn{2}{c}{SAA, $N = 100$} & \multicolumn{2}{c}{SAA, $N = 25$} \\
\cmidrule(lr){3-5} \cmidrule(lr){6-7} \cmidrule(lr){8-9} \cmidrule(lr){10-11}
 &  & opt. & time & gap & solved & time & solved & time & solved & time \\
 &  & [\%] & [s] & [\%] & [\%] & [s] & [\%] & [s] & [\%] & [s] \\
\midrule
small & 4 & 100 & 2.6 (5.0) & 0.0 & 100 & 0.02 (0.02) & 100 & 0.27 (0.26) & 100 & 0.07 (0.07) \\
 & 5 & 100 & 273 (754) & 0.0 & 100 & 0.04 (0.07) & 100 & 0.53 (0.58) & 100 & 0.14 (0.13) \\
 & 6 & 53 & 9429 (8495) & 10.8 & 100 & 0.05 (0.07) & 100 & 0.83 (0.86) & 100 & 0.11 (0.08) \\
\midrule
medium & 8 & 10 & 16275 (5240) & 30.7 & 100 & 0.05 (0.07) & 100 & 2.3 (2.5) & 100 & 0.23 (0.15) \\
 & 10 & 0 & 18000 (0.00) & 61.6 & 100 & 0.08 (0.11) & 100 & 9.2 (9.2) & 100 & 0.76 (0.71) \\
 & 12 & 0 & 18000 (0.00) & 82.4 & 100 & 0.09 (0.10) & 100 & 27 (32) & 100 & 1.4 (1.9) \\
 & 15 & -- & -- & -- & 100 & 0.09 (0.08) & 100 & 70 (71) & 100 & 4.3 (4.8) \\
\midrule
large & 20 & -- & -- & -- & 100 & 0.24 (0.44) & 95 & 1917 (4997) & 100 & 27 (42) \\
 & 30 & -- & -- & -- & 100 & 2.2 (2.4) & 50 & 10553 (8094) & 90 & 2372 (5424) \\
 & 50 & -- & -- & -- & 100 & 21 (17) & 0 & 18000 (0.00) & 0 & 18000 (0.00) \\
\bottomrule
\end{tabular}
 \caption{Share of the instances on which the respective model is solved to proven optimality within the time limit of five hours (opt., solved), mean solve time in seconds with the standard deviation in brackets and unsolved instances counted at the time limit (time), and mean final gap of the realisation-based formulation, the difference between the upper bound and the incumbent in percent of the incumbent, with solved instances counted as zero (gap), per class and number of requests $n$ over all fleet sizes and capacities.}
\label{tab:rq1solve}
\end{table}

\begin{table}[htbp]
\centering
\scriptsize
\setlength{\tabcolsep}{3pt}
\begin{tabular}{ccc@{\hspace{9pt}}cc@{\hspace{9pt}}cc@{\hspace{9pt}}cc@{\hspace{9pt}}ccc@{\hspace{9pt}}cc}
\toprule
$n$ & $K$ & $Q$ & inst. & sub- & \multicolumn{2}{c}{all subproblems} & \multicolumn{2}{c}{model} & \multicolumn{3}{c}{outcome [\%]} & gap & nodes \\
\cmidrule(lr){6-7} \cmidrule(lr){8-9} \cmidrule(lr){10-12}
 &  &  &  & problems & events & arcs & var. & constr. & opt. & time & mem. & [\%] & [$10^3$] \\
\midrule
4 & 1 & 3 & 10 & 15 & 93 & 127 & 592 & 1267 & 100 & 0 & 0 & 0.0 & 8 \\
 & 2 & 3 & 10 & 15 & 93 & 127 & 592 & 1267 & 100 & 0 & 0 & 0.0 & 3 \\
 & 3 & 3 & 10 & 15 & 93 & 127 & 592 & 1267 & 100 & 0 & 0 & 0.0 & 0 \\
5 & 1 & 3 & 10 & 31 & 233 & 336 & 1220 & 2627 & 100 & 0 & 0 & 0.0 & 318 \\
 & 2 & 3 & 10 & 31 & 233 & 336 & 1220 & 2627 & 100 & 0 & 0 & 0.0 & 950 \\
 & 3 & 3 & 10 & 31 & 233 & 336 & 1220 & 2627 & 100 & 0 & 0 & 0.0 & 15 \\
6 & 1 & 3 & 10 & 63 & 556 & 831 & 2627 & 5681 & 40 & 60 & 0 & 16.2 & 10581 \\
 & 2 & 3 & 10 & 63 & 556 & 831 & 2627 & 5681 & 30 & 70 & 0 & 14.8 & 15660 \\
 & 3 & 3 & 10 & 63 & 556 & 831 & 2627 & 5681 & 90 & 10 & 0 & 1.5 & 2528 \\
\midrule
8 & 2 & 3 & 10 & 255 & 3039 & 4976 & 12\,943 & 27\,775 & 0 & 100 & 0 & 44.7 & 4316 \\
 &  & 6 & 10 & 255 & 3151 & 5155 & 13\,123 & 28\,296 & 0 & 100 & 0 & 43.5 & 4684 \\
 & 3 & 3 & 10 & 255 & 3039 & 4976 & 12\,943 & 27\,775 & 20 & 80 & 0 & 17.7 & 3317 \\
 &  & 6 & 10 & 255 & 3151 & 5155 & 13\,123 & 28\,296 & 20 & 80 & 0 & 16.8 & 3117 \\
10 & 2 & 3 & 10 & 1023 & 16\,511 & 28\,621 & 67\,417 & 145\,642 & 0 & 100 & 0 & 80.6 & 523 \\
 &  & 6 & 10 & 1023 & 17\,138 & 29\,632 & 68\,428 & 148\,309 & 0 & 100 & 0 & 80.9 & 462 \\
 & 3 & 3 & 10 & 1023 & 16\,511 & 28\,621 & 67\,417 & 145\,642 & 0 & 100 & 0 & 41.9 & 501 \\
 &  & 6 & 10 & 1023 & 17\,138 & 29\,632 & 68\,428 & 148\,309 & 0 & 100 & 0 & 43.1 & 553 \\
12 & 2 & 3 & 10 & 4095 & 81\,868 & 150\,938 & 313\,048 & 656\,342 & 0 & 80 & 20 & 105.0 & 53 \\
 &  & 6 & 10 & 4095 & 85\,631 & 157\,363 & 319\,473 & 669\,167 & 0 & 70 & 30 & 107.0 & 52 \\
 & 3 & 3 & 10 & 4095 & 81\,868 & 150\,938 & 313\,048 & 656\,342 & 0 & 80 & 20 & 57.9 & 68 \\
 &  & 6 & 10 & 4095 & 85\,631 & 157\,363 & 319\,473 & 669\,167 & 0 & 70 & 30 & 59.6 & 55 \\
\bottomrule
\end{tabular}
 \caption{Realisation-based formulation with a time limit of five hours, per number of requests $n$, fleet size $K$ and vehicle capacity $Q$: number of instances and of subproblems, events and arcs summed over all subproblems, variables and constraints of the model, share of the instances in percent that are solved to proven optimality (opt.), stopped by the time limit (time) and stopped by the memory limit (mem.), mean final gap with solved instances counted as zero, and mean number of branch-and-bound nodes in thousands.
The sizes are means over the instances.}
\label{tab:exactsize}
\end{table}

\begin{table}[htbp]
\centering
\footnotesize
\setlength{\tabcolsep}{4.5pt}
\begin{tabular}{lc@{\hspace{11pt}}cc@{\hspace{11pt}}cc@{\hspace{11pt}}cc@{\hspace{11pt}}cc}
\toprule
class & $n$ & \multicolumn{2}{c}{exact} & \multicolumn{2}{c}{AP} & \multicolumn{2}{c}{SAA, $N = 100$} & \multicolumn{2}{c}{SAA, $N = 25$} \\
\cmidrule(lr){3-4} \cmidrule(lr){5-6} \cmidrule(lr){7-8} \cmidrule(lr){9-10}
 &  & mean & min & mean & min & mean & min & mean & min \\
 &  & [\%] & [\%] & [\%] & [\%] & [\%] & [\%] & [\%] & [\%] \\
\midrule
small & 4 & 100.0 (0.0)$^{*}$ & 100.0 & 98.8 (2.7) & 89.3 & 99.9 (0.5) & 97.4 & 98.2 (1.8) & 92.9 \\
 & 5 & 100.0 (0.0)$^{*}$ & 100.0 & 97.5 (4.3) & 83.7 & 99.8 (0.4) & 98.2 & 96.9 (2.7) & 87.0 \\
 & 6 & 99.9 (0.3)$^{*}$ & 98.6 & 95.7 (4.8) & 83.7 & 99.7 (0.6) & 97.4 & 97.8 (1.9) & 92.9 \\
\midrule
medium & 8 & 98.9 (1.9) & 92.6 & 97.0 (3.0) & 88.6 & 99.9 (0.3)$^{*}$ & 98.4 & 98.2 (1.2) & 94.9 \\
 & 10 & 96.7 (2.8) & 90.2 & 95.2 (2.9) & 89.0 & 99.7 (0.7)$^{*}$ & 97.2 & 96.9 (2.1) & 92.2 \\
 & 12 & 94.3 (3.5) & 87.7 & 94.8 (2.6) & 90.0 & 99.9 (0.2)$^{*}$ & 99.1 & 98.0 (1.0) & 95.0 \\
 & 15 & -- & -- & 94.1 (2.4) & 89.4 & 99.5 (0.5)$^{*}$ & 98.3 & 98.4 (1.1) & 96.5 \\
\midrule
large & 20 & -- & -- & 98.0 (1.6) & 93.9 & 99.8 (0.2)$^{*}$ & 99.3 & 97.9 (0.9) & 95.8 \\
 & 30 & -- & -- & 96.4 (2.3) & 90.4 & 99.1 (0.8)$^{*}$ & 96.6 & 97.6 (0.8) & 96.1 \\
 & 50 & -- & -- & 94.9 (2.0) & 90.2 & 89.5 (6.0) & 79.2 & 98.4 (0.9)$^{*}$ & 96.6 \\
\bottomrule
\end{tabular}
 \caption{Expected revenue of the commitments in percent of the best known value of the instance, the exact optimum where it is proven, as mean with the standard deviation in brackets and minimum per row.
Evaluations are exact up to $n = 20$, and at $n = 30$ and $50$ a commitment vector is evaluated exactly where at most 16 customers are uncertain and otherwise by a Monte Carlo estimate over 200 common patience scenarios (relative standard error below $1\,\%$).
The asterisk marks the highest mean of a row.}
\label{tab:rq1quality}
\end{table}

\begin{table}[htbp]
\centering
\scriptsize
\setlength{\tabcolsep}{3pt}
\begin{tabular}{lcccccccccccc}
\toprule
class & $n$ & \multicolumn{8}{c}{expected revenue in \% of the best known value} & \multicolumn{3}{c}{optimality gap} \\
\cmidrule(lr){3-10} \cmidrule(lr){11-13}
 & & $N = 10$ & $N = 20$ & $N = 30$ & $N = 50$ & $N = 75$ & $N = 100$ & $N = 150$ & $N = 200$ & $N^\ast$ & gap & limit \\
 & & [\%] & [\%] & [\%] & [\%] & [\%] & [\%] & [\%] & [\%] & & [\%] & [\%] \\
\midrule
small & 4 & 94.6 (10.5) & 98.3 (4.5) & 99.4 (1.5) & 99.6 (1.3) & 99.8 (0.9) & 99.8 (0.6) & 99.9 (0.3) & 99.9 (0.3)$^{*}$ & 200 & 0.3 & 0.8 \\
 & 5 & 94.7 (9.8) & 97.5 (6.0) & 98.6 (3.2) & 99.5 (1.3) & 99.6 (1.2) & 99.7 (0.9) & 99.9 (0.4) & 99.9 (0.1)$^{*}$ & 200 & 0.2 & 0.8 \\
 & 6 & 94.9 (7.6) & 97.8 (3.6) & 98.7 (2.5) & 99.3 (1.8) & 99.7 (1.0) & 99.8 (0.7) & 99.9 (0.5) & 99.9 (0.3)$^{*}$ & 200 & 0.2 & 1.0 \\
\midrule
medium & 8 & 94.9 (7.1) & 97.7 (4.4) & 98.6 (2.9) & 99.4 (1.8) & 99.7 (1.1) & 99.8 (0.6) & 99.9 (0.5) & 99.9 (0.2)$^{*}$ & 200 & 0.1 & 0.8 \\
 & 10 & 94.4 (7.4) & 97.7 (4.1) & 98.7 (2.6) & 99.5 (1.3) & 99.8 (0.7) & 99.8 (0.5) & 99.9 (0.3) & 99.9 (0.2)$^{*}$ & 200 & 0.4 & 1.1 \\
 & 12 & 94.4 (6.7) & 97.4 (3.0) & 98.5 (2.3) & 99.2 (1.3) & 99.6 (1.0) & 99.8 (0.7) & 99.9 (0.5) & 99.9 (0.2)$^{*}$ & 200 & 0.2 & 0.9 \\
 & 15 & 94.1 (5.1) & 97.3 (4.0) & 98.4 (2.3) & 99.4 (1.2) & 99.6 (0.9) & 99.7 (0.7) & 99.8 (0.5) & 99.9 (0.3)$^{*}$ & 200 & 0.2 & 0.9 \\
\midrule
large & 20 & 93.7 (4.2) & 97.5 (2.6) & 98.3 (2.3) & 99.1 (1.5) & 99.5 (1.0) & 99.8 (0.5) & 99.9 (0.3) & 99.9 (0.3)$^{*}$ & 50 & 0.6 & 1.2 \\
 & 30 & 94.0 (4.1) & 97.2 (2.5) & 98.4 (1.6) & 99.2 (1.1) & 99.5 (1.0)$^{*}$ & 99.3 (1.5) & 99.1 (1.6) & 97.7 (2.0) & 10 & 2.0 & 4.6 \\
 & 50 & 94.4 (3.5) & 97.6 (3.0) & 98.8 (2.0)$^{*}$ & 96.8 (6.2) & -- & -- & -- & -- & 10 & 4.6 & 7.8 \\
\bottomrule
\end{tabular}
 \caption{Sample average approximation with $N$ patience scenarios: expected revenue of its commitments in percent of the best known value, mean over the instances of a row and five scenario batches, with the mean spread over the batches in brackets.
At $n = 50$ only $N \leq 50$ is run.
The asterisk marks the highest mean of a row.
The statistical optimality gap is reported at the largest sample size $N^\ast$ at which all batches are solved, as the mean bound of the five batches minus the best known value, in percent of the latter, with its one-sided 95\,\% confidence limit, both as means over the instances.
At $n = 30$ and $50$ the best known values are partly Monte Carlo estimates, so these two rows are indicative.}
\label{tab:saaNquality}
\end{table}

\subsection{Effect of the service rate} \label{sec:RQ2}

Revenue-maximising commitments leave part of the accepting customers unserved.
We measure this by the \emph{service rate}, the expected number of served customers in percent of the expected number of accepting customers, and control it by a \emph{minimum service share} $\rho \in [0, 1]$, which requires that at least a share $\rho$ of the accepting customers is served in every realisation of positive probability.
In the realisation-based formulation, we add $\sum_{i \in F} g^F_i \geq \rho \, |F| \, \pi^n_F$ for every $\emptyset \neq F \subseteq R$, which enforces $\sum_{i \in F} y^F_i \geq \rho \, |F|$ if $\pi^n_F > 0$ and is void otherwise.
In the sample average approximation, we add $\sum_{i \in R} y^\nu_i \geq \rho \sum_{i \in R} \sum_{t \in \mathcal{T}_i : \, t \leq \vartheta^\nu_i} c_{it}$ for every scenario $\nu \in [N]$, where the right-hand side counts the customers who accept in scenario~$\nu$.
In the evaluation, a realisation in which the commitments do not admit this share is served with as many accepting customers as possible and, among these solutions, with maximum revenue.
Such realisations occur for the sample average approximation, whose commitments meet the requirement on its sample only, which is why its service rate at $\rho = 1$ can fall slightly below $100\,\%$.
Table~\ref{tab:rq2} reports, for $\rho \in \{0.5, 0.7, 0.8, 0.9, 1\}$, the expected revenue in percent of the value with $\rho = 0$ and the service rate, for the sample average approximation with $N = 100$ on the small and medium and $N = 25$ on the large instances, the realisation-based formulation on the small instances with $n \leq 5$, and the a-priori formulation, which serves every accepting customer.

Without the requirement, the revenue-maximising commitments serve only 52 to 77\,\% of the accepting customers, and within each class the share falls with the number of requests per vehicle.
Requiring half of them costs at most 0.5\,\% of revenue and raises the service rate by up to 14 points, $\rho = 0.8$ reaches 85 to 100\,\% at a cost of up to 4\,\%, and serving every accepting customer costs 1 to 6\,\% on the small and medium instances, where the a-priori formulation attains the same values or slightly better ones.
On the large instances, the sample average approximation with $\rho = 1$ is mostly unsolved with 50 requests and loses up to 8.3\,\%, whereas the commitments of the a-priori formulation, which serve every accepting customer, cost at most 3.5\,\%.
As the a-priori formulation is exact when every accepting customer must be served (Section~\ref{sec:model}) and solves within seconds, it is the method of choice in this case.
On the large instances with 20 requests the a-priori formulation even exceeds the base with $\rho = 0$ by 0.1\,\%, as the $N = 25$ commitments are 2.1\,\% below the best known values.
With 50 requests the constrained model ends the five hours with mean gaps of 6 to 8\,\%, so the sample average approximation falls to 93\,\% at $\rho = 0.9$ and 92\,\% at $\rho = 1$, whereas the a-priori formulation shows that full service costs 3.5\,\% there.

The offered acceptance probabilities $p_i(x_i)$ show how the right to reject is used in the first stage.
Lottery offers with an acceptance probability below $0.1$ are rare, at most $0.2\,\%$ of the customers for the realisation-based formulation and $0.2$ to $1.4\,\%$ for the sample average approximation, and three quarters or more of their offers are accepted with a probability of at least one half.
The realisation-based formulation withholds the offer from $6$ to $9\,\%$ of the customers and the sample average approximation from at most $0.1\,\%$, whereas the a-priori formulation withholds $44$ to $47\,\%$, as it commits only to the customers of its planned tours.
In the solutions of the realisation-based formulation and the sample average approximation, 18 to 39\,\% of the served customers share the vehicle with another customer for part of their ride, with rides that are 2 to 4\,\% longer than the direct ride on average.
The a-priori formulation, which cannot reject, pools more, with 30 to 47\,\% of its customers sharing and rides 4 to 5\,\% longer.

The right to reject is thus exercised heavily in the second stage but not exploited by unreliable offers in the first, and it is worth only a few percent of revenue, so a provider who values reliability can commit to serving every booking at a known price.

\begin{table}[htbp]
\centering
\scriptsize
\setlength{\tabcolsep}{3pt}
\begin{tabular}{llccccccccccccc}
\toprule
method & class & $n$ & \multicolumn{6}{c}{expected revenue [\% of $\rho = 0$]} & \multicolumn{6}{c}{service rate [\%]} \\
\cmidrule(lr){4-9} \cmidrule(lr){10-15}
 & & & $\rho = 0.5$ & $0.7$ & $0.8$ & $0.9$ & $1$ & AP & $\rho = 0$ & $0.5$ & $0.7$ & $0.8$ & $0.9$ & $1$ \\
\midrule
SAA & small ($N = 100$) & 4 & 100.0 & 98.9 & 98.9 & 98.9 & 98.9 & 99.0 & 68.0 & 80.4 & 97.2 & 100.0 & 100.0 & 100.0 \\
 &  & 5 & 99.9 & 97.8 & 97.4 & 97.4 & 97.4 & 97.7 & 61.6 & 75.5 & 95.2 & 99.4 & 100.0 & 100.0 \\
 &  & 6 & 99.5 & 96.8 & 96.1 & 96.0 & 96.0 & 96.0 & 59.5 & 71.7 & 95.2 & 99.1 & 100.0 & 100.0 \\
\cmidrule(lr){2-15}
 & medium ($N = 100$) & 8 & 100.0 & 99.1 & 98.4 & 97.0 & 97.0 & 97.1 & 74.5 & 74.8 & 86.9 & 93.1 & 99.9 & 99.9 \\
 &  & 10 & 100.0 & 98.5 & 97.5 & 95.0 & 95.0 & 95.5 & 66.4 & 69.6 & 84.3 & 91.6 & 100.0 & 100.0 \\
 &  & 12 & 100.0 & 98.5 & 96.9 & 94.7 & 94.7 & 94.9 & 62.1 & 68.7 & 84.5 & 90.8 & 100.0 & 100.0 \\
 &  & 15 & 99.9 & 98.1 & 96.3 & 94.1 & 94.1 & 94.6 & 54.4 & 64.7 & 81.4 & 90.5 & 100.0 & 100.0 \\
\cmidrule(lr){2-15}
 & large ($N = 25$) & 20 & 100.0 & 99.7 & 99.3 & 98.8 & 97.8 & 100.1 & 77.4 & 80.6 & 85.6 & 90.4 & 95.2 & 99.9 \\
 &  & 30 & 99.9 & 99.5 & 98.6 & 97.2 & 95.7 & 98.7 & 65.9 & 70.6 & 80.3 & 86.7 & 94.4 & 99.7 \\
 &  & 50 & 99.5 & 98.1 & 95.8 & 93.2 & 91.7 & 96.5 & 52.4 & 61.8 & 76.0 & 84.6 & 93.3 & 99.1 \\
\midrule
exact & small & 4 & 100.0 & 98.8 & 98.8 & 98.8 & 98.8 & 98.8 & 74.9 & 75.8 & 97.5 & 100.0 & 100.0 & 100.0 \\
 &  & 5 & 100.0 & 97.9 & 97.6 & 97.5 & 97.5 & 97.5 & 67.6 & 69.7 & 94.2 & 99.1 & 100.0 & 100.0 \\
\bottomrule
\end{tabular}
 \caption{Minimum service share $\rho$: expected revenue in percent of the same method with $\rho = 0$, with the a-priori formulation (AP) relative to the same base, and attained service rate in percent, mean per row.
The realisation-based formulation is run on the small instances with $n \leq 5$.}
\label{tab:rq2}
\end{table}

\subsection{Simple commitment rules} \label{sec:RQ3}

\begin{figure}[htbp]
\centering
\includegraphics[width=\textwidth]{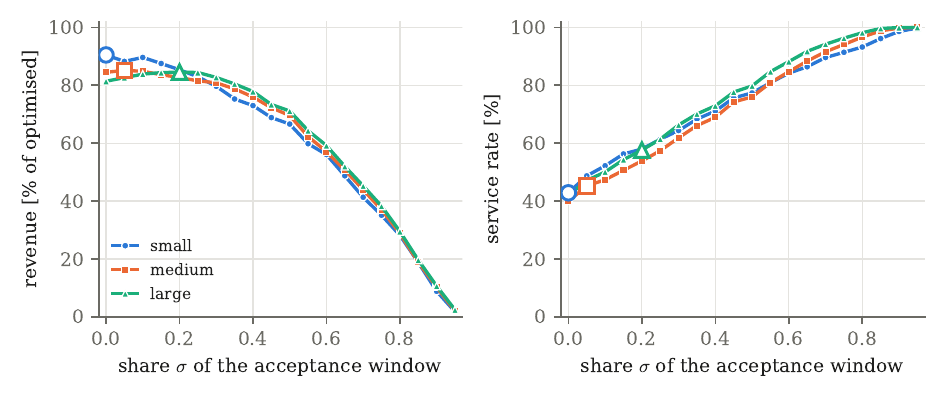}
\caption{Uniform detour allowance with the share $\sigma$ of the acceptance window: expected revenue in percent of the best known value of the instance (left) and service rate (right), mean per class.
Hollow markers show the best fixed share of each class.}
\label{fig:rq3curve}
\end{figure}

A provider without an optimisation model may announce the same relative detour to every customer.
We evaluate the \emph{uniform detour allowance} $x_i = e_{i^-} + \lceil \sigma \alpha \tau_i \rceil$, which grants every customer the same share $\sigma \in \{0, 0.05, \ldots, 0.95\}$ of the acceptance window, with the second stage of Section~\ref{sec:setupFull} against the best known value of the instance.
Any rule that commits the planned arrival times of a deterministic routing, for instance of a DARP with a maximum detour, is an a-priori plan and therefore dominated by the a-priori formulation, which optimises exactly such plans, so the uniform allowance is the benchmark that needs no optimisation at all.
Figure~\ref{fig:rq3curve} shows the revenue and the service rate per class and share.

The best fixed share is 0 on the small, 0.05 on the medium and 0.20 on the large instances and attains 90.5, 85.2 and 84.6\,\% of the best known value, and the best share of every instance raises this to 94.1, 89.6 and 88.3\,\%.
Beyond a share of 0.3 the revenue falls steeply and vanishes as the share approaches the window end, while the service rate rises from about 40 to 100\,\%.
The mean best share of an instance grows with the load, from 0.01 at 1.3 to 0.33 at 16.7 requests per vehicle, and the loss of the fixed share grows with the load only on the small instances, from 3 to 17\,\%, whereas it varies between 12 and 17\,\% without a trend on the medium and large instances.

The best uniform strategy thus promises nearly the direct ride to everyone and relies on the second stage to reject the surplus, yet even at its best share it forgoes 10 to 15\,\% of the revenue, whereas the a-priori formulation, which commits individually within seconds and serves every accepting customer, forgoes at most 8\,\% at every load.
The optimisation models thus owe their advantage to the choice of the customers and of their individual commitments, which the right to reject alone does not replace.

In answer to the three questions, the realisation-based formulation is a reference for up to five requests and, on half of the instances, for six requests, the sample average approximation with $N = 100$ is within 0.5\,\% of the best known value up to 20 requests, and the a-priori formulation solves every instance within seconds at a loss of 1 to 6\,\%.
Revenue-maximising commitments serve only 52 to 77\,\% of the accepting customers, and serving all of them costs up to 6\,\% of revenue.
The best uniform detour allowance forgoes 10 to 15\,\% against the optimised commitments, and its loss grows with the load only on the small instances.

\section{Conclusion} \label{sec:conclusion}
We introduced the \ac{DARPSC}, in which a ridepooling provider announces a binding arrival commitment to each customer, each customer accepts with a probability that decreases in the committed time, and the provider then serves a revenue-maximising subset of the accepting customers with a fleet of capacitated vehicles.
Already the evaluation of a commitment vector is $\textsf{\#P}$-hard.
We derived an exact event-based formulation over all realisations and two heuristics, an a-priori formulation and a sample average approximation.
On Manhattan taxi instances with up to 50 requests, the exact formulation proves optimality within five hours for up to five requests and on half of the instances with six, the sample average approximation stays within 0.5\,\% of the best known expected revenue up to 20 requests, and the a-priori formulation solves every instance in seconds at a loss of 1 to 6\,\%.
A statistical upper bound places the best commitments found within 1.2\,\% of the optimum on average for up to 20 requests at the 95\,\% confidence level.
Revenue-maximising commitments serve only 52 to 77\,\% of the accepting customers, yet serving all of them costs up to 6\,\% of revenue, whereas the best uniform detour allowance forgoes 10 to 15\,\%.

Our results are subject to limitations.
The model is static, with all requests known when the commitments are announced, and customers decide independently according to acceptance functions that the provider knows.
The study uses a linear acceptance function, varied only in its slope (Appendix \ref{app:sens}) and instances with at most 50 requests.
Optimality is proven on all instances only up to five requests, and beyond that the quality statements rest on the best known values and on statistical bounds.
Rejecting an accepting customer is free in the model, although it harms the provider's reputation in practice.

Three directions deserve further research.
First, as rejection is free, an offer with a very small acceptance probability is never worse than withholding the offer.
Such lottery offers are rare in our results, and a rejection cost would remove the incentive for them.
Second, the linear relaxation of the realisation-based formulation is weak, so a decomposition over the realisations with stronger bounds on the second stage is the natural route to exact solutions of larger instances.
Third, a rolling-horizon variant that re-optimises the open commitments, with acceptance functions estimated from offer-acceptance data, would test the commitments under dynamic requests and misspecification.
 
\subsection*{CRediT authorship contribution statement}
\noindent\textbf{Julian Golak:} Conceptualization, Methodology, Software, Validation, Formal analysis, Investigation, Data curation, Writing -- original draft, Writing -- review \& editing, Visualization.
\textbf{Arne Schulz:} Conceptualization, Methodology, Formal analysis, Investigation, Writing -- original draft, Writing -- review \& editing, Visualization.

\subsection*{Funding}
\noindent This research did not receive any specific grant from funding agencies in the public, commercial, or not-for-profit sectors.

\subsection*{Declaration of competing interest}
\noindent The authors declare that they have no known competing financial interests or personal relationships that could have appeared to influence the work reported in this paper.

\subsection*{Data availability}
\noindent The instances are derived from the public trip records of the New York City Taxi and Limousine Commission.
The instance files, the code and the results are available from the authors on request.

\subsection*{Acknowledgements}
\noindent The computations were performed on the high-performance computing cluster Hummel-2 of the University of Hamburg.

\subsection*{Declaration of generative AI and AI-assisted technologies in the manuscript preparation process}
\noindent During the preparation of this work the authors used Claude (Anthropic) to assist with the writing of the manuscript, the generation of code and the checking and completion of the proofs.
After using this tool, the authors verified and edited the content as needed and take full responsibility for the content of the published article.

\newpage
\appendix
\renewcommand{\theequation}{A.\arabic{equation}}
\setcounter{equation}{0}
\renewcommand{\thetable}{A.\arabic{table}}
\setcounter{table}{0}
\renewcommand{\thefigure}{A.\arabic{figure}}
\setcounter{figure}{0}
\section{Appendix} \label{sec:appendix}
\subsection{Proof of Theorem~\ref{thm:complexity}} \label{app:complexity}
\begin{proof}{Proof.}
We reduce from the counting problem $\#$\textsc{Knapsack}: given positive integers $b_1, \ldots, b_m$ and $L$, compute the number $N(L) = \bigl|\{W \subseteq M : b(W) \leq L\}\bigr|$ of subsets of the item set $M = \{1, \ldots, m\}$ whose weight $b(W) = \sum_{i \in W} b_i$ does not exceed $L$.
The class $\textsf{\#P}$ was introduced by \citet{valiant1979permanent}, and counting the feasible solutions of a knapsack problem is $\textsf{\#P}$-complete~\citep{dyer1993mildly}.
We write $\mathcal{I}_{\mathrm{knap}} = (b_1, \ldots, b_m, L)$ for such an instance.
Let $\mathcal{I}_{\mathrm{knap}}$ be given and write $b_{\max} = \max_{i} b_i$.
For $k \in \{0, \ldots, m\}$, let $N_k(L)$ be the number of subsets $W \subseteq M$ with exactly $k$ elements and $b(W) \leq L$, so that $N(L) = \sum_{k=0}^{m} N_k(L)$.
The numbers $N_0(L) = 1$ and $N_1(L) = |\{i \in M : b_i \leq L\}|$ are immediate.
We show that, for any fixed $k \in \{2, \ldots, m\}$, the number $N_k(L)$ can be computed in polynomial time from the expected revenues of $m+1$ instances $\mathcal{I}_{\mathrm{sc}}(k,p)$ of the \ac{DARPSC}, which differ only in the acceptance probability $p$.
Applying this once for every $k$ then yields $N(L)$, concluding our proof.

Fix $k \in \{2, \ldots, m\}$ and a rational acceptance probability $p \in (0,1)$.
We construct the instance $\mathcal{I}_{\mathrm{sc}}(k,p)$ with $n = m$ requests, in which request~$i \in R$ represents item~$i$ of $\mathcal{I}_{\mathrm{knap}}$ and every customer accepts with probability $p$.
The construction uses the constants $\Delta = n (b_{\max} + 1) + L + 1$, $w_i = \Delta + b_i$ for $i \in R$, and $C_k = 2k(\Delta+1) + 2L - 1$.
The pickup and delivery locations of $\mathcal{I}_{\mathrm{sc}}(k,p)$ are the leaves of a star whose centre is the depot $0$.
The pickup location $i^+$ of request~$i$ is a leaf at distance $w_i$ from the depot, and its delivery location $i^-$ is a separate leaf at distance $1$.
The travel times are symmetric.
Those between the depot and the locations of customer~$i$ are $t_{0,i^+} = w_i$, $t_{0,i^-} = 1$ and $\tau_i = t_{i^+ i^-} = w_i + 1$, and those between the locations of two customers $i \neq j$ are $t_{i^+ j^+} = w_i + w_j$, $t_{i^+ j^-} = w_i + 1$ and $t_{i^- j^-} = 2$.
They are the shortest-path distances in the star, so they satisfy the triangle inequality.
There is $K = 1$ vehicle of arbitrary capacity $Q \geq 1$, every request is for $q_i = 1$ person and yields revenue $a_i = 1$, and the request times are $r_i = w_i = t_{0,i^+}$, so that $e_{i^-} = r_i + \tau_i = 2 w_i + 1$.
As $k \geq 2$, we have $C_k - e_{i^-} = 2(k-1)(\Delta+1) + 2(L - b_i) \geq 2(\Delta + 1 - b_i) > 0$ for every request~$i$.
Every request is announced the commitment $x_i = C_k$, and the acceptance probability functions are those of Eq.~\eqref{eq:paf} with the slopes $s_i = (1-p) / (C_k - e_{i^-}) > 0$.
By construction, $p_i(C_k) = p$ for every request~$i$, and $\ell_{i^-} = e_{i^-} + 1/s_i = e_{i^-} + (C_k - e_{i^-})/(1-p) > C_k$, so the commitment lies inside the delivery time window $[e_{i^-}, \ell_{i^-}]$.
All travel times, request times and commitments of $\mathcal{I}_{\mathrm{sc}}(k,p)$ are bounded by a polynomial in $n$, $b_{\max}$ and $L$, and the slopes $s_i$ are ratios of such numbers and of $p$, so the instance has polynomial encoding length.

We first show that the vehicle can serve a set $S \subseteq R$ of requests within the commitments if and only if $|S| (\Delta+1) + b(S) \leq k (\Delta+1) + L$, where $b(S) = \sum_{i \in S} b_i$ is the total weight of the corresponding items.
Consider a tour that serves exactly the requests in $S$.
It visits the $2|S|$ leaves $i^+$ and $i^-$, $i \in S$, and the travel time between any two leaves is the sum of their distances from the depot.
From leaving the depot to returning to it, the tour therefore travels for $2 \sum_{i \in S} (t_{0,i^+} + t_{0,i^-}) = 2\bigl(w(S) + |S|\bigr)$ time units, where $w(S) = \sum_{i \in S} w_i$, whatever the order of the visits.
By the precedence constraints, the last location before the return to the depot is a delivery location, at distance $1$ from the depot, and the vehicle leaves the depot at time $0$ at the earliest, so the last delivery of the tour takes place at time $2\bigl(w(S) + |S|\bigr) - 1$ at the earliest.
Conversely, every order of the visits that respects the precedence and the capacity constraints, for instance serving the requests one after the other, attains this time without waiting.
By the triangle inequality, the vehicle cannot reach $i^+$ before time $t_{0,i^+} = w_i = r_i$, so service at a pickup location never has to wait for the request time.
All other deliveries of the tour take place earlier, and all requests are announced the same commitment $C_k$.
Hence, $S$ can be served if and only if $2 w(S) + 2|S| - 1 \leq C_k$, and substituting $w_i = \Delta + b_i$ and $C_k = 2k(\Delta+1) + 2L - 1$ yields the stated condition.

We claim that, for every realisation $F$ with $|F| \leq k$,
\begin{equation} \label{eq:complexityCases}
  \mathrm{rev}(x,F) = \begin{cases}
    |F| & \text{if } |F| < k, \\
    k & \text{if } |F| = k \text{ and } b(F) \leq L, \\
    k - 1 & \text{if } |F| = k \text{ and } b(F) > L .
  \end{cases}
\end{equation}
As shown above, a set $S$ can be served if and only if $|S|(\Delta+1) + b(S) \leq k(\Delta+1) + L$, and since all revenues are equal to one, $\mathrm{rev}(x,F)$ is the largest cardinality of a subset of $F$ that can be served.
If $|S| \leq k-1$, then $|S|(\Delta+1) + b(S) \leq (k-1)(\Delta+1) + n b_{\max} < k(\Delta+1) + L$, as $\Delta + 1 > nb_{\max}$.
Hence, every set of at most $k-1$ requests can be served.
If $|S| \geq k+1$, then $|S|(\Delta+1) + b(S) \geq (k+1)(\Delta+1) > k(\Delta+1) + L$, as $\Delta + 1 > L$.
Hence, no set of more than $k$ requests can be served.
If $|S| = k$, the condition reduces to $b(S) \leq L$.
The three cases of Eq.~\eqref{eq:complexityCases} follow, the second and the third because $F$ is the only subset of $F$ with $k$ elements while all of its subsets with $k-1$ elements can be served.
For $|F| > k$, we have $\mathrm{rev}(x,F) \in \{k-1, k\}$, but these values are not needed below.

All customers accept with the same probability $p$, so $\mathbb{P}(F \mid x) = p^{|F|} (1-p)^{n - |F|}$ depends on $F$ only through its cardinality.
With $\varrho_j = \sum_{F \subseteq R, |F| = j} \mathrm{rev}(x,F)$, which does not depend on $p$, as neither the travel times nor the commitment $C_k$ do, we obtain
\[
  \mathbb{E}_{F \mid x}\bigl[\mathrm{rev}(x,F)\bigr] = \sum_{j=0}^{n} \varrho_j \, p^j (1-p)^{n-j}
  \qquad\text{and}\qquad
  \frac{\mathbb{E}_{F \mid x}\bigl[\mathrm{rev}(x,F)\bigr]}{(1-p)^n} = \sum_{j=0}^{n} \varrho_j \, z^j
\]
with $z = p/(1-p)$.
The right-hand side is a polynomial of degree at most $n$ in $z$, and $p \mapsto p/(1-p)$ is injective on $(0,1)$.
Evaluating the expected revenue of the $n+1$ instances $\mathcal{I}_{\mathrm{sc}}(k, p_0), \ldots, \mathcal{I}_{\mathrm{sc}}(k, p_n)$ with $p_l = (l+1)/(n+2)$, i.e.~$z_l = (l+1)/(n+1-l)$, thus yields a linear system in the unknowns $\varrho_0, \ldots, \varrho_n$ whose Vandermonde matrix has distinct nodes and is non-singular.
Its entries and right-hand sides are rationals of polynomial encoding length, so the solution is obtained in polynomial time by Gaussian elimination.

The realisations $F \subseteq R$ with $|F| = k$ correspond to the subsets of $M$ with $k$ elements, so Eq.~\eqref{eq:complexityCases} gives $\varrho_k = k \, N_k(L) + (k-1)\bigl(\binom{n}{k} - N_k(L)\bigr)$ and therefore
\[
  N_k(L) = \varrho_k - (k-1)\binom{n}{k} .
\]
Hence, $N_k(L)$ is obtained in polynomial time from $n+1$ evaluations of the expected revenue.
Repeating the construction for every $k \in \{2, \ldots, n\}$ requires $(n-1)(n+1)$ evaluations and yields $N(L) = N_0(L) + N_1(L) + \sum_{k=2}^{n} N_k(L)$.
This is a polynomial-time Turing reduction from $\#$\textsc{Knapsack}, so computing the expected revenue of a given commitment vector is $\textsf{\#P}$-hard.\nobreak\Halmos
\end{proof}

\subsection{Preprocessing of the event graph} \label{app:preprocessing}

The pruning of Section~\ref{sec:eventGraph} computes the bounds by the following recursions of \citet{gaul2025tight}.
For $v \in V \setminus \{(0, \ldots, 0)\}$, the earliest service start $B^{LB}_v = \max\{e_{v_1}, \min_{w} (B^{LB}_w + t_{w_1 v_1})\}$ is computed over the pickup events $w$ with $(w,v) \in A$, where the depot event counts as a pickup event with $B^{LB}_{(0, \ldots, 0)} = 0$.
The latest service start $B^{UB}_v = \min\{\ell_{v_1}, \max_{w} (B^{UB}_w - t_{v_1 w_1})\}$ is computed over the delivery events $w$ with $(v,w) \in A$, where $B^{UB}_v = \ell_{v_1}$ for the delivery events $(i^-, 0, \ldots, 0)$ of an otherwise empty vehicle.
Restricting the predecessors to pickup events and the successors to delivery events is valid, as removing from a tour every request not involved in $v$ leaves a prefix of pickup events and a suffix of delivery events around $v$, never delays the remaining visits by the triangle inequality, and does not change $v$.
Both recursions are well defined although the event graph contains cycles, since the bounds of the pickup events depend only on pickup predecessors with one request fewer on board and those of the delivery events only on delivery successors with one request fewer on board, so that each group is computed in order of the number of requests on board and the other group takes its bounds from it.
An event without such a predecessor, or an event other than $(i^-, 0, \ldots, 0)$ without such a successor, receives $B^{LB}_v = \infty$ or $B^{UB}_v = -\infty$, respectively, as the minimum and the maximum over an empty set.
Events with $B^{UB}_v < B^{LB}_v$ and arcs $(v,w)$ with $B^{LB}_v + t_{v_1 w_1} > B^{UB}_w$ occur in no tour that is feasible for some commitment vector and are removed, and the computation is repeated until no further event or arc is removed.
In our setting without separate service times, ride time limits or a return deadline, the recursions are those of \citet{gaul2025tight} with the corresponding terms omitted.
For an event with two requests on board, the recursions compare the earliest arrival over both pickup orders with the latest start that allows one of the two delivery orders, which are the pairwise compatibility tests of \citet{cordeau2006branch,gaul2022event} without ride time limits, and the bounds of larger tuples are only tighter by the triangle inequality.
The propagation therefore covers these tests, which we do not apply separately.
After the last iteration, $[B^{LB}_v, B^{UB}_v] \subseteq [e_{v_1}, \ell_{v_1}]$ is the time window of every remaining event $v \in V \setminus \{(0, \ldots, 0)\}$.

\subsection{Valid inequalities of the a-priori formulation} \label{app:tight}

Section~\ref{sec:computationFull} solves the a-priori formulation of Section~\ref{sec:APmodel} with the following valid inequalities, which transfer the time windows $[B^{LB}_v, B^{UB}_v]$ of the events from the preprocessing of Section~\ref{sec:eventGraph} to the location-indexed variables $B_j$.
For every location $j \in P \cup D$, the window of the event $(j, 0, \ldots, 0)$, at which no other request is on board, equals the location window $[e_j, \ell_j]$, as the direct ride of the request from the depot is feasible throughout the window.
Hence the windows of the locations themselves cannot be tightened, and the event windows enter through arc-indexed terms.
For an arc $a = (v, w) \in A$, let $LB_a = \max\{B^{LB}_w, B^{LB}_v + t_{v_1 w_1}\}$ be a lower bound on the service start time at $w_1$ and $UB_a = \min\{B^{UB}_v, B^{UB}_w - t_{v_1 w_1}\}$ an upper bound on the service start time at $v_1$ if the arc is used, with $UB_a = B^{UB}_v$ for the arcs into the depot event.
Since at most one event of a location is visited and exactly one used arc enters and one leaves it if the request is included, the inequalities
\begin{align*}
B_j &\geq \sum_{v \in V : v_1 = j} \; \sum_{a \in \delta^{in}(v)} LB_a \, \xi_a & \forall i \in R, \; j \in \{i^+, i^-\}, \\
B_j &\leq \sum_{v \in V : v_1 = j} \; \sum_{a \in \delta^{out}(v)} UB_a \, \xi_a + \ell_j \, (1 - y_i) & \forall i \in R, \; j \in \{i^+, i^-\}
\end{align*}
are valid.
They are the bounds of \citet[][Constraints~10]{gaul2025tight} with the event bounds $B^{LB}_v$ and $B^{UB}_v$ replaced by the arc bounds $LB_a$ and $UB_a$, the upper bound stated on the leaving arcs, and the term $\ell_j (1 - y_i)$ for the locations of the requests that are not included.
They are effective here because the objective is a weighted sum of the service start times $B_{i^-}$.
As soon as the linear relaxation routes flow over an arc that arrives late, the lower bound lifts $B_{i^-}$ and lowers the objective, whereas Constraints~\eqref{eq:NB4} alone are relaxed by the big-$M$ terms for fractional flows.
The solution constructed in the proof of Theorem~\ref{thm:APexact} satisfies both inequalities, as the tours of the plan are feasible for the commitment vector that the plan induces and the bounds of the preprocessing hold for every such tour, so Theorem~\ref{thm:APexact} holds for the formulation with these inequalities as well.
They add $4n$ constraints, so the size stated in the theorem is unaffected.

\subsection{Sensitivity to the tolerance factor} \label{app:sens}

We repeat the comparison of Section~\ref{sec:RQ1} on the small and medium instances with the tolerance factors $\alpha = 0.5$ and $\alpha = 2$, on the same requests and fleets, for the a-priori formulation, the sample average approximation with $N = 100$ and, with four and five requests, the realisation-based formulation.
Table~\ref{tab:sens} reports the results.
A longer acceptance window raises the attainable revenue, to 110 to 116\,\% of its value at $\alpha = 1$ for $\alpha = 2$ against 92 to 95\,\% for $\alpha = 0.5$, and the ranking of the methods does not change.
The sample average approximation stays within 0.6\,\% of the best value found in every row, and the a-priori formulation loses at most 3.5, 5.4 and 3.8\,\% at $\alpha = 0.5$, $1$ and $2$, where from six requests on the best value found is that of the better of the two heuristics.
The difficulty grows steeply with $\alpha$: at $\alpha = 2$ the realisation-based formulation proves optimality on only 73\,\% of the instances with five requests within five hours, and the sample models are solved on 72, 60 and 22\,\% of the instances with 10, 12 and 15 requests, so the commitments evaluated there are partly incumbents.

\begin{table}[htbp]
\centering
\footnotesize
\setlength{\tabcolsep}{3.5pt}
\begin{tabular}{lc@{\hspace{10pt}}cccc@{\hspace{10pt}}cccc@{\hspace{10pt}}cccc}
\toprule
class & $n$ & \multicolumn{4}{c}{$\alpha = 0.5$} & \multicolumn{4}{c}{$\alpha = 1$} & \multicolumn{4}{c}{$\alpha = 2$} \\
\cmidrule(lr){3-6} \cmidrule(lr){7-10} \cmidrule(lr){11-14}
 &  & rev. & exact & AP & SAA & rev. & exact & AP & SAA & rev. & exact & AP & SAA \\
 &  & [\%] & [\%] & [\%] & [\%] & [\%] & [\%] & [\%] & [\%] & [\%] & [\%] & [\%] & [\%] \\
\midrule
small & 4 & 95.2 & 100.0$^{*}$ & 99.8 & 99.9 & 100.0 & 100.0$^{*}$ & 98.8 & 99.9 & 109.5 & 100.0$^{*}$ & 98.1 & 99.5 \\
 & 5 & 93.5 & 100.0$^{*}$ & 98.7 & 100.0 & 100.0 & 100.0$^{*}$ & 97.5 & 99.8 & 113.8 & 100.0$^{*}$ & 97.0 & 99.4 \\
 & 6 & 93.0 & -- & 97.9 & 100.0$^{*}$ & 100.0 & -- & 96.0 & 100.0$^{*}$ & 114.9 & -- & 96.2 & 99.9$^{*}$ \\
\midrule
medium & 8 & 93.2 & -- & 98.2 & 99.9$^{*}$ & 100.0 & -- & 97.1 & 100.0$^{*}$ & 111.4 & -- & 98.4 & 100.0$^{*}$ \\
 & 10 & 92.8 & -- & 97.5 & 100.0$^{*}$ & 100.0 & -- & 95.4 & 99.9$^{*}$ & 112.7 & -- & 97.9 & 99.9$^{*}$ \\
 & 12 & 91.8 & -- & 97.0 & 100.0$^{*}$ & 100.0 & -- & 94.9 & 100.0$^{*}$ & 114.3 & -- & 96.5 & 100.0$^{*}$ \\
 & 15 & 91.9 & -- & 96.5 & 100.0$^{*}$ & 100.0 & -- & 94.6 & 100.0$^{*}$ & 116.0 & -- & 96.2 & 99.9$^{*}$ \\
\bottomrule
\end{tabular}
 \caption{Tolerance factor $\alpha$: best expected revenue found on the instance in percent of its value at $\alpha = 1$ (rev.), and expected revenue of the commitments of the realisation-based formulation (exact), the a-priori formulation (AP) and the sample average approximation with $N = 100$ (SAA) in percent of the best value found by these three methods at the respective $\alpha$, as means per row.
The asterisk marks the highest mean of a row and $\alpha$.}
\label{tab:sens}
\end{table}


\begin{thebibliography}{63}
\providecommand{\natexlab}[1]{#1}
\providecommand{\url}[1]{\texttt{#1}}
\expandafter\ifx\csname urlstyle\endcsname\relax
  \providecommand{\doi}[1]{doi: #1}\else
  \providecommand{\doi}{doi: \begingroup \urlstyle{rm}\Url}\fi

\bibitem[Agatz et~al.(2011)Agatz, Campbell, Fleischmann, and
  Savelsbergh]{agatz2011time}
Niels Agatz, Ann Campbell, Moritz Fleischmann, and Martin Savelsbergh.
\newblock Time slot management in attended home delivery.
\newblock \emph{Transportation Science}, 45\penalty0 (3):\penalty0 435--449,
  2011.
\newblock \doi{10.1287/trsc.1100.0346}.

\bibitem[Angelelli et~al.(2017)Angelelli, Archetti, Filippi, and
  Vindigni]{angelelli2017probabilistic}
Enrico Angelelli, Claudia Archetti, Carlo Filippi, and Michele Vindigni.
\newblock The probabilistic orienteering problem.
\newblock \emph{Computers \& Operations Research}, 81:\penalty0 269--281, 2017.
\newblock \doi{10.1016/j.cor.2016.12.025}.

\bibitem[Anzenhofer et~al.(2025)Anzenhofer, Schmidbaur, Klein, and
  Steinhardt]{anzenhofer2025potential}
Fabian Anzenhofer, Simon Schmidbaur, Robert Klein, and Claudius Steinhardt.
\newblock The potential of governmental regulation on shared mobility-on-demand
  systems.
\newblock \emph{Transportation Research Part A: Policy and Practice},
  192:\penalty0 104360, 2025.
\newblock \doi{10.1016/j.tra.2024.104360}.

\bibitem[Bertsimas et~al.(1990)Bertsimas, Jaillet, and
  Odoni]{bertsimas1990priori}
Dimitris~J. Bertsimas, Patrick Jaillet, and Amedeo~R. Odoni.
\newblock A priori optimization.
\newblock \emph{Operations Research}, 38\penalty0 (6):\penalty0 1019--1033,
  1990.
\newblock \doi{10.1287/opre.38.6.1019}.

\bibitem[Birge and Louveaux(2011)]{birge2011introduction}
John~R. Birge and Fran{\c{c}}ois Louveaux.
\newblock \emph{Introduction to stochastic programming}.
\newblock Springer Series in Operations Research and Financial Engineering.
  Springer, New York, 2 edition, 2011.
\newblock \doi{10.1007/978-1-4614-0237-4}.

\bibitem[Bujak and Kucharski(2026)]{bujak2026balancing}
Micha{\l} Bujak and Rafa{\l} Kucharski.
\newblock Balancing profit and traveller acceptance in ride-pooling
  personalised fares.
\newblock \emph{European Journal of Operational Research}, 333\penalty0
  (1):\penalty0 101--116, 2026.
\newblock \doi{10.1016/j.ejor.2025.12.025}.

\bibitem[Campbell and Thomas(2008)]{campbell2008probabilistic}
Ann~M. Campbell and Barrett~W. Thomas.
\newblock Probabilistic traveling salesman problem with deadlines.
\newblock \emph{Transportation Science}, 42\penalty0 (1):\penalty0 1--21, 2008.
\newblock \doi{10.1287/trsc.1070.0203}.

\bibitem[Cordeau(2006)]{cordeau2006branch}
Jean-Fran{\c{c}}ois Cordeau.
\newblock A branch-and-cut algorithm for the dial-a-ride problem.
\newblock \emph{Operations Research}, 54\penalty0 (3):\penalty0 573--586, 2006.
\newblock \doi{10.1287/opre.1060.0283}.

\bibitem[Cordeau and Laporte(2007)]{cordeau2007dial}
Jean-Fran{\c{c}}ois Cordeau and Gilbert Laporte.
\newblock The dial-a-ride problem: Models and algorithms.
\newblock \emph{Annals of Operations Research}, 153\penalty0 (1):\penalty0
  29--46, 2007.
\newblock \doi{10.1007/s10479-007-0170-8}.

\bibitem[Dupa{\v{c}}ov{\'a}(2006)]{dupacova2006optimization}
Jitka Dupa{\v{c}}ov{\'a}.
\newblock Optimization under exogenous and endogenous uncertainty.
\newblock In Ladislav Luk{\'a}{\v{s}}, editor, \emph{Proceedings of the 24th
  International Conference Mathematical Methods in Economics ({MME} 2006)},
  pages 131--136. University of West Bohemia, 2006.

\bibitem[Dyer et~al.(1993)Dyer, Frieze, Kannan, Kapoor, Perkovic, and
  Vazirani]{dyer1993mildly}
Martin Dyer, Alan Frieze, Ravi Kannan, Ajai Kapoor, Ljubomir Perkovic, and
  Umesh Vazirani.
\newblock A mildly exponential time algorithm for approximating the number of
  solutions to a multidimensional knapsack problem.
\newblock \emph{Combinatorics, Probability and Computing}, 2\penalty0
  (3):\penalty0 271--284, 1993.
\newblock \doi{10.1017/S0963548300000675}.

\bibitem[Fleckenstein et~al.(2023)Fleckenstein, Klein, and
  Steinhardt]{fleckenstein2023recent}
David Fleckenstein, Robert Klein, and Claudius Steinhardt.
\newblock Recent advances in integrating demand management and vehicle routing:
  A methodological review.
\newblock \emph{European Journal of Operational Research}, 306\penalty0
  (2):\penalty0 499--518, 2023.
\newblock \doi{10.1016/j.ejor.2022.04.032}.

\bibitem[Gaul et~al.(2021)Gaul, Klamroth, and Stiglmayr]{gaul2021solving}
Daniela Gaul, Kathrin Klamroth, and Michael Stiglmayr.
\newblock Solving the dynamic dial-a-ride problem using a rolling-horizon
  event-based graph.
\newblock In Matthias M{\"u}ller-Hannemann and Federico Perea, editors,
  \emph{21st Symposium on Algorithmic Approaches for Transportation Modelling,
  Optimization, and Systems ({ATMOS} 2021)}, volume~96 of \emph{Open Access
  Series in Informatics ({OASIcs})}, pages 8:1--8:16. Schloss Dagstuhl --
  Leibniz-Zentrum f{\"u}r Informatik, 2021.
\newblock \doi{10.4230/OASIcs.ATMOS.2021.8}.

\bibitem[Gaul et~al.(2022)Gaul, Klamroth, and Stiglmayr]{gaul2022event}
Daniela Gaul, Kathrin Klamroth, and Michael Stiglmayr.
\newblock Event-based {MILP} models for ridepooling applications.
\newblock \emph{European Journal of Operational Research}, 301\penalty0
  (3):\penalty0 1048--1063, 2022.
\newblock \doi{10.1016/j.ejor.2021.11.053}.

\bibitem[Gaul et~al.(2025)Gaul, Klamroth, Pfeiffer, Stiglmayr, and
  Schulz]{gaul2025tight}
Daniela Gaul, Kathrin Klamroth, Christian Pfeiffer, Michael Stiglmayr, and Arne
  Schulz.
\newblock A tight formulation for the dial-a-ride problem.
\newblock \emph{European Journal of Operational Research}, 321\penalty0
  (2):\penalty0 363--382, 2025.
\newblock \doi{10.1016/j.ejor.2024.09.028}.

\bibitem[Gendreau et~al.(1995)Gendreau, Laporte, and
  S{\'e}guin]{gendreau1995exact}
Michel Gendreau, Gilbert Laporte, and Ren{\'e} S{\'e}guin.
\newblock An exact algorithm for the vehicle routing problem with stochastic
  demands and customers.
\newblock \emph{Transportation Science}, 29\penalty0 (2):\penalty0 143--155,
  1995.
\newblock \doi{10.1287/trsc.29.2.143}.

\bibitem[Goel and Grossmann(2006)]{goel2006class}
Vikas Goel and Ignacio~E. Grossmann.
\newblock A class of stochastic programs with decision dependent uncertainty.
\newblock \emph{Mathematical Programming}, 108\penalty0 (2--3):\penalty0
  355--394, 2006.
\newblock \doi{10.1007/s10107-006-0715-7}.

\bibitem[Golak and Schulz(2026)]{golak2026ride}
Julian Golak and Arne Schulz.
\newblock Ride-time inequalities for the event-based formulation of the
  dial-a-ride problem.
\newblock arXiv preprint arXiv:2611.12134, 2026.

\bibitem[Gschwind and Irnich(2015)]{gschwind2015effective}
Timo Gschwind and Stefan Irnich.
\newblock Effective handling of dynamic time windows and its application to
  solving the dial-a-ride problem.
\newblock \emph{Transportation Science}, 49\penalty0 (2):\penalty0 335--354,
  2015.
\newblock \doi{10.1287/trsc.2014.0531}.

\bibitem[Haferkamp(2024)]{haferkamp2024design}
Jarmo Haferkamp.
\newblock Design of multi-optional pickup time offers in ride-sharing systems.
\newblock \emph{EURO Journal on Transportation and Logistics}, 13:\penalty0
  100134, 2024.
\newblock \doi{10.1016/j.ejtl.2024.100134}.

\bibitem[Haferkamp and Ehmke(2022)]{haferkamp2022effectiveness}
Jarmo Haferkamp and Jan~Fabian Ehmke.
\newblock Effectiveness of demand and fulfillment control in dynamic fleet
  management of ride-sharing systems.
\newblock \emph{Networks}, 79\penalty0 (3):\penalty0 314--337, 2022.
\newblock \doi{10.1002/net.22062}.

\bibitem[Heilporn et~al.(2011)Heilporn, Cordeau, and
  Laporte]{heilporn2011integer}
G{\'e}raldine Heilporn, Jean-Fran{\c{c}}ois Cordeau, and Gilbert Laporte.
\newblock An integer {L}-shaped algorithm for the dial-a-ride problem with
  stochastic customer delays.
\newblock \emph{Discrete Applied Mathematics}, 159\penalty0 (9):\penalty0
  883--895, 2011.
\newblock \doi{10.1016/j.dam.2011.01.021}.

\bibitem[Hellemo et~al.(2018)Hellemo, Barton, and
  Tomasgard]{hellemo2018decision}
Lars Hellemo, Paul~I. Barton, and Asgeir Tomasgard.
\newblock Decision-dependent probabilities in stochastic programs with
  recourse.
\newblock \emph{Computational Management Science}, 15\penalty0 (3--4):\penalty0
  369--395, 2018.
\newblock \doi{10.1007/s10287-018-0330-0}.

\bibitem[Ho and Haugland(2011)]{ho2011local}
Sin~C. Ho and Dag Haugland.
\newblock Local search heuristics for the probabilistic dial-a-ride problem.
\newblock \emph{OR Spectrum}, 33\penalty0 (4):\penalty0 961--988, 2011.
\newblock \doi{10.1007/s00291-009-0175-6}.

\bibitem[Ho et~al.(2018)Ho, Szeto, Kuo, Leung, Petering, and Tou]{ho2018survey}
Sin~C. Ho, Wai~Yuen Szeto, Yong-Hong Kuo, Janny M.~Y. Leung, Matthew Petering,
  and Terence W.~H. Tou.
\newblock A survey of dial-a-ride problems: Literature review and recent
  developments.
\newblock \emph{Transportation Research Part B: Methodological}, 111:\penalty0
  395--421, 2018.
\newblock \doi{10.1016/j.trb.2018.02.001}.

\bibitem[Hosni et~al.(2014)Hosni, Naoum-Sawaya, and Artail]{hosni2014shared}
Hadi Hosni, Joe Naoum-Sawaya, and Hassan Artail.
\newblock The shared-taxi problem: Formulation and solution methods.
\newblock \emph{Transportation Research Part B: Methodological}, 70:\penalty0
  303--318, 2014.
\newblock \doi{10.1016/j.trb.2014.09.011}.

\bibitem[Jabali et~al.(2015)Jabali, Leus, Van~Woensel, and
  de~Kok]{jabali2015self}
Ola Jabali, Roel Leus, Tom Van~Woensel, and Ton de~Kok.
\newblock Self-imposed time windows in vehicle routing problems.
\newblock \emph{OR Spectrum}, 37\penalty0 (2):\penalty0 331--352, 2015.
\newblock \doi{10.1007/s00291-013-0348-1}.

\bibitem[Jaillet(1985)]{jaillet1985probabilistic}
Patrick Jaillet.
\newblock \emph{Probabilistic traveling salesman problems}.
\newblock PhD thesis, Massachusetts Institute of Technology, 1985.

\bibitem[Jaillet(1988)]{jaillet1988priori}
Patrick Jaillet.
\newblock A priori solution of a traveling salesman problem in which a random
  subset of the customers are visited.
\newblock \emph{Operations Research}, 36\penalty0 (6):\penalty0 929--936, 1988.
\newblock \doi{10.1287/opre.36.6.929}.

\bibitem[Jonsbr{\aa}ten et~al.(1998)Jonsbr{\aa}ten, Wets, and
  Woodruff]{jonsbraten1998class}
Tore~W. Jonsbr{\aa}ten, Roger J.-B. Wets, and David~L. Woodruff.
\newblock A class of stochastic programs with decision dependent random
  elements.
\newblock \emph{Annals of Operations Research}, 82:\penalty0 83--106, 1998.
\newblock \doi{10.1023/A:1018943626786}.

\bibitem[Klein et~al.(2019)Klein, Neugebauer, Ratkovitch, and
  Steinhardt]{klein2019differentiated}
Robert Klein, Michael Neugebauer, Dimitri Ratkovitch, and Claudius Steinhardt.
\newblock Differentiated time slot pricing under routing considerations in
  attended home delivery.
\newblock \emph{Transportation Science}, 53\penalty0 (1):\penalty0 236--255,
  2019.
\newblock \doi{10.1287/trsc.2017.0738}.

\bibitem[Kleywegt et~al.(2002)Kleywegt, Shapiro, and
  {Homem-de-Mello}]{kleywegt2002sample}
Anton~J. Kleywegt, Alexander Shapiro, and Tito {Homem-de-Mello}.
\newblock The sample average approximation method for stochastic discrete
  optimization.
\newblock \emph{SIAM Journal on Optimization}, 12\penalty0 (2):\penalty0
  479--502, 2002.
\newblock \doi{10.1137/S1052623499363220}.

\bibitem[K{\"o}hler et~al.(2020)K{\"o}hler, Ehmke, and
  Campbell]{kohler2020flexible}
Charlotte K{\"o}hler, Jan~Fabian Ehmke, and Ann~Melissa Campbell.
\newblock Flexible time window management for attended home deliveries.
\newblock \emph{Omega}, 91:\penalty0 102023, 2020.
\newblock \doi{10.1016/j.omega.2019.01.001}.

\bibitem[Laumanns et~al.(2014)Laumanns, Prestwich, and
  Kawas]{laumanns2014distribution}
Marco Laumanns, Steven Prestwich, and Ban Kawas.
\newblock Distribution shaping and scenario bundling for stochastic programs
  with endogenous uncertainty.
\newblock Technical Report 2014-5, Stochastic Programming E-Print Series,
  Humboldt-Universit{\"a}t zu Berlin, 2014.

\bibitem[Lu et~al.(2022)Lu, Wu, and Yu]{lu2022sample}
Chang Lu, Yuehui Wu, and Shanchuan Yu.
\newblock A sample average approximation approach for the stochastic
  dial-a-ride problem on a multigraph with user satisfaction.
\newblock \emph{European Journal of Operational Research}, 302\penalty0
  (3):\penalty0 1031--1044, 2022.
\newblock \doi{10.1016/j.ejor.2022.01.033}.

\bibitem[Mackert(2019)]{mackert2019choice}
Jochen Mackert.
\newblock Choice-based dynamic time slot management in attended home delivery.
\newblock \emph{Computers \& Industrial Engineering}, 129:\penalty0 333--345,
  2019.
\newblock \doi{10.1016/j.cie.2019.01.048}.

\bibitem[Molenbruch et~al.(2017{\natexlab{a}})Molenbruch, Braekers, and
  Caris]{molenbruch2017typology}
Yves Molenbruch, Kris Braekers, and An~Caris.
\newblock Typology and literature review for dial-a-ride problems.
\newblock \emph{Annals of Operations Research}, 259\penalty0 (1--2):\penalty0
  295--325, 2017{\natexlab{a}}.
\newblock \doi{10.1007/s10479-017-2525-0}.

\bibitem[Molenbruch et~al.(2017{\natexlab{b}})Molenbruch, Braekers, Caris, and
  Vanden~Berghe]{molenbruch2017multi}
Yves Molenbruch, Kris Braekers, An~Caris, and Greet Vanden~Berghe.
\newblock Multi-directional local search for a bi-objective dial-a-ride problem
  in patient transportation.
\newblock \emph{Computers \& Operations Research}, 77:\penalty0 58--71,
  2017{\natexlab{b}}.
\newblock \doi{10.1016/j.cor.2016.07.020}.

\bibitem[Pantuso and Hewitt(2025)]{pantuso2025lshaped}
Giovanni Pantuso and Mike Hewitt.
\newblock The {L}-shaped method for stochastic programs with decision-dependent
  uncertainty.
\newblock \emph{Mathematical Programming}, 2025.
\newblock \doi{10.1007/s10107-025-02246-9}.
\newblock Published online.

\bibitem[Paquay et~al.(2020)Paquay, Crama, and Pironet]{paquay2020recovery}
C{\'e}lia Paquay, Yves Crama, and Thierry Pironet.
\newblock Recovery management for a dial-a-ride system with real-time
  disruptions.
\newblock \emph{European Journal of Operational Research}, 280\penalty0
  (3):\penalty0 953--969, 2020.
\newblock \doi{10.1016/j.ejor.2019.08.006}.

\bibitem[Parragh(2011)]{parragh2011introducing}
Sophie~N. Parragh.
\newblock Introducing heterogeneous users and vehicles into models and
  algorithms for the dial-a-ride problem.
\newblock \emph{Transportation Research Part C: Emerging Technologies},
  19\penalty0 (5):\penalty0 912--930, 2011.
\newblock \doi{10.1016/j.trc.2010.06.002}.

\bibitem[Parragh et~al.(2015)Parragh, Pinho~de Sousa, and
  Almada-Lobo]{parragh2015dial}
Sophie~N. Parragh, Jorge Pinho~de Sousa, and Bernardo Almada-Lobo.
\newblock The dial-a-ride problem with split requests and profits.
\newblock \emph{Transportation Science}, 49\penalty0 (2):\penalty0 311--334,
  2015.
\newblock \doi{10.1287/trsc.2014.0520}.

\bibitem[Pfeiffer and Schulz(2022{\natexlab{a}})]{pfeiffer2022alns}
Christian Pfeiffer and Arne Schulz.
\newblock An {ALNS} algorithm for the static dial-a-ride problem with ride and
  waiting time minimization.
\newblock \emph{OR Spectrum}, 44\penalty0 (1):\penalty0 87--119,
  2022{\natexlab{a}}.
\newblock \doi{10.1007/s00291-021-00656-7}.

\bibitem[Pfeiffer and Schulz(2022{\natexlab{b}})]{pfeiffer2022lower}
Christian Pfeiffer and Arne Schulz.
\newblock A new lower bound for the static dial-a-ride problem with ride and
  waiting time minimization.
\newblock In Michael Freitag, Aseem Kinra, Herbert Kotzab, and Nicole Megow,
  editors, \emph{Dynamics in Logistics ({LDIC} 2022)}, Lecture Notes in
  Logistics, pages 231--243. Springer, 2022{\natexlab{b}}.
\newblock \doi{10.1007/978-3-031-05359-7_19}.

\bibitem[Psaraftis(1980)]{psaraftis1980dynamic}
Harilaos~N. Psaraftis.
\newblock A dynamic programming solution to the single vehicle many-to-many
  immediate request dial-a-ride problem.
\newblock \emph{Transportation Science}, 14\penalty0 (2):\penalty0 130--154,
  1980.
\newblock \doi{10.1287/trsc.14.2.130}.

\bibitem[Qu and Bard(2015)]{qu2015branch}
Yuan Qu and Jonathan~F. Bard.
\newblock A branch-and-price-and-cut algorithm for heterogeneous pickup and
  delivery problems with configurable vehicle capacity.
\newblock \emph{Transportation Science}, 49\penalty0 (2):\penalty0 254--270,
  2015.
\newblock \doi{10.1287/trsc.2014.0524}.

\bibitem[Riedler and Raidl(2018)]{riedler2018solving}
Martin Riedler and G{\"u}nther Raidl.
\newblock Solving a selective dial-a-ride problem with logic-based {Benders}
  decomposition.
\newblock \emph{Computers \& Operations Research}, 96:\penalty0 30--54, 2018.
\newblock \doi{10.1016/j.cor.2018.03.008}.

\bibitem[Rist and Forbes(2021)]{rist2021new}
Yannik Rist and Michael~A. Forbes.
\newblock A new formulation for the dial-a-ride problem.
\newblock \emph{Transportation Science}, 55\penalty0 (5):\penalty0 1113--1135,
  2021.
\newblock \doi{10.1287/trsc.2021.1044}.

\bibitem[Rist and Forbes(2022)]{rist2022column}
Yannik Rist and Michael~A. Forbes.
\newblock A column generation and combinatorial {Benders} decomposition
  algorithm for the selective dial-a-ride-problem.
\newblock \emph{Computers \& Operations Research}, 140:\penalty0 105649, 2022.
\newblock \doi{10.1016/j.cor.2021.105649}.

\bibitem[Ritzinger et~al.(2022)Ritzinger, Puchinger, Rudloff, and
  Hartl]{ritzinger2022comparison}
Ulrike Ritzinger, Jakob Puchinger, Christian Rudloff, and Richard~F. Hartl.
\newblock Comparison of anticipatory algorithms for a dial-a-ride problem.
\newblock \emph{European Journal of Operational Research}, 301\penalty0
  (2):\penalty0 591--608, 2022.
\newblock \doi{10.1016/j.ejor.2021.10.060}.

\bibitem[Ropke and Cordeau(2009)]{ropke2009branch}
Stefan Ropke and Jean-Fran{\c{c}}ois Cordeau.
\newblock Branch and cut and price for the pickup and delivery problem with
  time windows.
\newblock \emph{Transportation Science}, 43\penalty0 (3):\penalty0 267--286,
  2009.
\newblock \doi{10.1287/trsc.1090.0272}.

\bibitem[Ropke et~al.(2007)Ropke, Cordeau, and Laporte]{ropke2007models}
Stefan Ropke, Jean-Fran{\c{c}}ois Cordeau, and Gilbert Laporte.
\newblock Models and branch-and-cut algorithms for pickup and delivery problems
  with time windows.
\newblock \emph{Networks}, 49\penalty0 (4):\penalty0 258--272, 2007.
\newblock \doi{10.1002/net.20177}.

\bibitem[Schilde et~al.(2014)Schilde, Doerner, and
  Hartl]{schilde2014integrating}
Michael Schilde, Karl~F. Doerner, and Richard~F. Hartl.
\newblock Integrating stochastic time-dependent travel speed in solution
  methods for the dynamic dial-a-ride problem.
\newblock \emph{European Journal of Operational Research}, 238\penalty0
  (1):\penalty0 18--30, 2014.
\newblock \doi{10.1016/j.ejor.2014.03.005}.

\bibitem[Schmidt et~al.(2026)Schmidt, Golak, Schulz, and
  Fliedner]{schmidt2026optimal}
Lina Schmidt, Julian Golak, Arne Schulz, and Malte Fliedner.
\newblock Optimal service commitments in traveling salesman problems with
  stochastic demand.
\newblock arXiv preprint arXiv:2609.11950, 2026.

\bibitem[Schulz and Pfeiffer(2024)]{schulz2024using}
Arne Schulz and Christian Pfeiffer.
\newblock Using fixed paths to improve branch-and-cut algorithms for
  precedence-constrained routing problems.
\newblock \emph{European Journal of Operational Research}, 312\penalty0
  (2):\penalty0 456--472, 2024.
\newblock \doi{10.1016/j.ejor.2023.07.002}.

\bibitem[Schulz and Pfeiffer(2026)]{schulz2026efficient}
Arne Schulz and Christian Pfeiffer.
\newblock Efficient insertion and reoptimization algorithms for a
  customer-oriented dynamic dial-a-ride problem.
\newblock \emph{OR Spectrum}, 48\penalty0 (2):\penalty0 541--586, 2026.
\newblock \doi{10.1007/s00291-026-00847-0}.

\bibitem[{Sharif Azadeh} et~al.(2022){Sharif Azadeh}, Atasoy, Ben-Akiva,
  Bierlaire, and Maknoon]{sharifazadeh2022choice}
Shadi {Sharif Azadeh}, Bilge Atasoy, Moshe~E. Ben-Akiva, Michel Bierlaire, and
  Yousef Maknoon.
\newblock Choice-driven dial-a-ride problem for demand responsive mobility
  service.
\newblock \emph{Transportation Research Part B: Methodological}, 161:\penalty0
  128--149, 2022.
\newblock \doi{10.1016/j.trb.2022.04.008}.

\bibitem[Spliet and Gabor(2015)]{spliet2015time}
Remy Spliet and Adriana~F. Gabor.
\newblock The time window assignment vehicle routing problem.
\newblock \emph{Transportation Science}, 49\penalty0 (4):\penalty0 721--731,
  2015.
\newblock \doi{10.1287/trsc.2013.0510}.

\bibitem[Valiant(1979)]{valiant1979permanent}
Leslie~G. Valiant.
\newblock The complexity of computing the permanent.
\newblock \emph{Theoretical Computer Science}, 8\penalty0 (2):\penalty0
  189--201, 1979.
\newblock \doi{10.1016/0304-3975(79)90044-6}.

\bibitem[Wa{\ss}muth et~al.(2023)Wa{\ss}muth, K{\"o}hler, Agatz, and
  Fleischmann]{wassmuth2023demand}
Katrin Wa{\ss}muth, Charlotte K{\"o}hler, Niels Agatz, and Moritz Fleischmann.
\newblock Demand management for attended home delivery---a literature review.
\newblock \emph{European Journal of Operational Research}, 311\penalty0
  (3):\penalty0 801--815, 2023.
\newblock \doi{10.1016/j.ejor.2023.01.056}.

\bibitem[Wilson et~al.(1971)Wilson, Sussman, Wong, and
  Higonnet]{wilson1971scheduling}
N.~H.~M. Wilson, J.~M. Sussman, H.-K. Wong, and B.~T. Higonnet.
\newblock Scheduling algorithms for a dial-a-ride system.
\newblock Technical Report USL TR-70-13, Urban Systems Laboratory,
  Massachusetts Institute of Technology, Cambridge, MA, 1971.

\bibitem[Xiang et~al.(2008)Xiang, Chu, and Chen]{xiang2008study}
Zhihai Xiang, Chengbin Chu, and Haoxun Chen.
\newblock The study of a dynamic dial-a-ride problem under time-dependent and
  stochastic environments.
\newblock \emph{European Journal of Operational Research}, 185\penalty0
  (2):\penalty0 534--551, 2008.
\newblock \doi{10.1016/j.ejor.2007.01.007}.

\bibitem[Yang et~al.(2016)Yang, Strauss, Currie, and Eglese]{yang2016choice}
Xinan Yang, Arne~K. Strauss, Christine S.~M. Currie, and Richard Eglese.
\newblock Choice-based demand management and vehicle routing in e-fulfillment.
\newblock \emph{Transportation Science}, 50\penalty0 (2):\penalty0 473--488,
  2016.
\newblock \doi{10.1287/trsc.2014.0549}.

\end{thebibliography}
\end{document}